\documentclass[11pt,twoside]{article}
\usepackage{amsmath,amssymb,amsthm}
\usepackage{hyperref}
\hypersetup{
	pdftitle={Intrinsic BBM formulas and the Rademacher property},
	pdfauthor={Hongyan Sun, Xiangyu Tang and Yuan Zhou},
	colorlinks,
	citecolor=black,
	filecolor=black,
	linkcolor=black,
	urlcolor=black}

\makeatletter
\newcommand*{\mint}[1]{%
	\mint@l{#1}{}%
}
\newcommand*{\mint@l}[2]{%
	\@ifnextchar\limits{%
		\mint@l{#1}%
	}{%
		\@ifnextchar\nolimits{%
			\mint@l{#1}%
		}{%
			\@ifnextchar\displaylimits{%
				\mint@l{#1}%
			}{%
				\mint@s{#2}{#1}%
			}%
		}%
	}%
}
\newcommand*{\mint@s}[2]{%
	\@ifnextchar_{%
		\mint@sub{#1}{#2}%
	}{%
		\@ifnextchar^{%
			\mint@sup{#1}{#2}%
		}{%
			\mint@{#1}{#2}{}{}%
		}%
	}%
}
\def\mint@sub#1#2_#3{%
	\@ifnextchar^{%
		\mint@sub@sup{#1}{#2}{#3}%
	}{%
		\mint@{#1}{#2}{#3}{}%
	}%
}
\def\mint@sup#1#2^#3{%
	\@ifnextchar_{%
		\mint@sup@sub{#1}{#2}{#3}%
	}{%
		\mint@{#1}{#2}{}{#3}%
	}%
}
\def\mint@sub@sup#1#2#3^#4{%
	\mint@{#1}{#2}{#3}{#4}%
}
\def\mint@sup@sub#1#2#3_#4{%
	\mint@{#1}{#2}{#4}{#3}%
}
\newcommand*{\mint@}[4]{%
	\mathop{}%
	\mkern-\thinmuskip
	\mathchoice{%
		\mint@@{#1}{#2}{#3}{#4}%
		\displaystyle\textstyle\scriptstyle
	}{%
		\mint@@{#1}{#2}{#3}{#4}%
		\textstyle\scriptstyle\scriptstyle
	}{%
		\mint@@{#1}{#2}{#3}{#4}%
		\scriptstyle\scriptscriptstyle\scriptscriptstyle
	}{%
		\mint@@{#1}{#2}{#3}{#4}%
		\scriptscriptstyle\scriptscriptstyle\scriptscriptstyle
	}%
	\mkern-\thinmuskip
	\int#1%
	\ifx\\#3\\\else_{#3}\fi
	\ifx\\#4\\\else^{#4}\fi
}
\newcommand*{\mint@@}[7]{%
	\begingroup
	\sbox0{$#5\int\m@th$}%
	\sbox2{$#5\int_{}\m@th$}%
	\dimen2=\wd0
	\let\mint@limits=#1\relax
	\ifx\mint@limits\relax
	\sbox4{$#5\int_{\kern1sp}^{\kern1sp}\m@th$}%
	\ifdim\wd4>\wd2
	\let\mint@limits=\nolimits
	\else
	\let\mint@limits=\limits
	\fi
	\fi
	\ifx\mint@limits\displaylimits
	\ifx#5\displaystyle
	\let\mint@limits=\limits
	\fi
	\fi
	\ifx\mint@limits\limits
	\sbox0{$#7#3\m@th$}%
	\sbox2{$#7#4\m@th$}%
	\ifdim\wd0>\dimen2
	\dimen2=\wd0
	\fi
	\ifdim\wd2>\dimen2
	\dimen2=\wd2
	\fi
	\fi
	\rlap{%
		$#5%
		\vcenter{%
			\hbox to\dimen2{%
				\hss
				$#6{#2}\m@th$%
				\hss
			}%
		}%
		$%
	}%
	\endgroup
}
\usepackage{mathrsfs}
\usepackage{amssymb}
\usepackage{amsmath}
\usepackage{amsthm}
\usepackage{amsfonts}
\usepackage{color}

\definecolor{myhighlightcolor}{rgb}{1,1,0}

\usepackage[cp1252]{inputenc}

\usepackage{mathrsfs}

\allowdisplaybreaks

\usepackage{titletoc}
\titlecontents{section}[0pt]{\addvspace{2pt}\filright}
{\contentspush{\thecontentslabel\ }}
{}{\titlerule*[8pt]{.}\contentspage}

\def\rr{{\mathbb R}}
\def\rn{{{\rr}^n}}

\def\dist{{\mathop\mathrm{\,dist\,}}}
\def\loc{{\mathop\mathrm{\,loc\,}}}

\def\lip{{\mathop\mathrm{\,Lip}}}

\def\bint{{\ifinner\rlap{\bf\kern.35em--}
		\int\else\rlap{\bf\kern.45em--}\int\fi}\ignorespaces}

\def\bbint{{\ifinner\rlap{\bf\kern.35em--}
		\hspace{0.078cm}\int\else\rlap{\bf\kern.45em--}\int\fi}\ignorespaces}

\def\dfrac{\displaystyle\frac}

\newcommand{\R}{\mathbb{R}}

\newtheorem{thm}{Theorem}[section]
\newtheorem{lem}[thm]{Lemma}%
\newtheorem{prop}[thm]{Proposition}%
\newtheorem{rem}[thm]{Remark}%
\newtheorem{cor}[thm]{Corollary}%
\newtheorem{defn}[thm]{Definition}%
\numberwithin{equation}{section}

\newtheoremstyle{customproof}%
{\topsep}%
{\topsep}%
{\itshape}%
{0pt}%
{\bfseries}%
{.}%
{0.5em}%
{}%

\theoremstyle{customproof}

\title
{\Large\bf
	Intrinsic BBM formulas and the Rademacher property
	{\footnotetext{
			\endgraf}
	}
}
\author{Hongyan Sun, Xiangyu Tang and Yuan Zhou}
\begin{document}
	
	\arraycolsep=1pt
	\allowdisplaybreaks
	\maketitle
	\begin{center}
		\begin{minipage}{13.5cm}\small
			\noindent{\bf Abstract.}\quad
			\setlength{\parindent}{2em}
			Given a diffusion $A$ on $\mathbb R^n$, we prove the equivalence
			of the following three statements for each $1\le p<\infty$.
			
			(i) The Rademacher property holds for $A$, that is,
			the intrinsic differential and distance structures determined
			by $A$ coincide.
			
			(ii) An intrinsic Bourgain--Brezis--Mironescu (BBM) formula
			involving the diffusion $A$ holds, that is, the local $p$-energy
			involving $A$ is approximated by certain nonlocal energies
			determined by the intrinsic distance $d_A$.
			
			(iii) The BBM formula on the measurable Riemannian manifold
			$(\mathbb R^n,A^{-1})$ holds, that is, the local $p$-energy
			on $(\mathbb R^n,A^{-1})$ is approximated by nonlocal energies
			determined by the corresponding Riemannian distance and volume.
			
			Consequently, both BBM formulas hold if $n=1$, or if $n\ge2$
			and the diffusion $A$ is upper semicontinuous almost everywhere.
			If $n\ge2$ and the diffusion $A$ fails to be upper semicontinuous
			on a set of positive measure, we give examples illustrating
			both the validity and the failure of these BBM formulas.
			
			We further extend the equivalence of \textup{(i)} and
			\textup{(iii)} to Lipschitz manifolds equipped with measurable,
			locally uniformly elliptic Riemannian metrics. We assume at most
			Euclidean volume growth and test the BBM formula on compactly
			supported Sobolev functions.
			
		\end{minipage}
	\end{center}
	\section{Introduction}
	
	The Bourgain--Brezis--Mironescu formula
	\cite{BourgainBrezisMironescu2001} states that, for each
	$1\le p<\infty$, the local $p$-energy can be approximated
	by nonlocal energies. More precisely,
	\begin{equation}
		\lim_{s \to 1^-} (1-s) \iint_{\rn \times \rn} \frac{|u(x) - u(y)|^p}{|x - y|^{n + sp}} \, dxdy = K_{n,p} \int_{\rn} |Du(x)|^p \, dx
	\end{equation}
	for all \(u \in W^{1,p}(\rn)\),
	where \[ K_{n,p}=\frac{1}{p} \int_{\mathbb{S}^{n - 1}} \vert e_n \cdot \omega \vert^p d\sigma(\omega).\]
	
	Inspired by the above BBM formula,  we consider the  approximation of the
	local \( p \)-energy involving a diffusion $A$ on $\mathbb R^n$,
	\[ \mathcal{E}_{A,p}(u) =  \int_{\rn} \vert \sqrt{A} Du \vert^p dx.\]
	Throughout this paper, we call $A$ a diffusion in $\mathbb R^n$ if \( A: \mathbb{R}^n \to \mathbb{R}^{n \times n} \)
	is a measurable symmetric matrix-valued function satisfying, for almost every $x\in\mathbb R^n$,
	\[ \frac{1}{L} \vert \xi \vert^2 \leq \sum_{i,j = 1}^n a_{ij}(x) \xi_i \xi_j \leq L \vert \xi \vert^2 \quad \quad\forall \xi \in \mathbb{R}^n , \]
	where \( L > 1 \) is a constant.  Briefly, we write \( A \in \mathcal{A}_L(\mathbb{R}^n) \).
	In view of the role of the Euclidean distance in (1.1), we ask whether
	$\mathcal{E}_{A,p}(u)$ can be approximated by nonlocal energies involving the intrinsic distance $d_A$ determined by $A$, where
	\[
	d_A(x,y)
	:=
	\sup\left\{
	|u(x)-u(y)|:
	u\in\lip_{\loc}(\mathbb R^n),\
	|\sqrt A\,Du|\le1
	\ \text{a.e. in }\mathbb R^n
	\right\}.
	\]
	In particular, does the following identity
	\begin{equation}
		\label{eq:bbm-volume}
		\lim_{\alpha\to 1^-}
		(1-\alpha)
		\iint_{\mathbb R^n\times\mathbb R^n}
		\frac{|u(y)-u(x)|^p}
		{d_A(x,y)^{\alpha p}
			\left|B_{d_A}\bigl(x,d_A(x,y)\bigr)\right|}
		\,dy\,dx
		= \frac{nK_{n,p}}{\omega_{n-1}}
		\int_{\mathbb R^n}
		|\sqrt A Du|^p\,dx
	\end{equation}
	hold for each $u\in W^{1,p}(\mathbb R^n)$?
	Here $B_{d_A}(x,r)$ denotes the $d_A$-ball of radius $r$ centered at $x$,
	and $\omega_{n-1}$ denotes the surface area of $\mathbb S^{n-1}$.
	The volume term in (1.2) is motivated by the identity
	$|B(x,|x-y|)|=(\omega_{n-1}/n)|x-y|^n$ for Euclidean balls.
	
	Meanwhile, the diffusion $A$ gives a measurable Riemannian metric $g_A$
	on $\mathbb R^n$ in the sense that, for almost all $x\in\mathbb R^n$,
	the tensor $g_{A,x}$ is given by
	$$g_{A,x}(\xi,\xi)=\langle A(x)^{-1}\xi,\xi\rangle\quad\forall  \xi\in T_x\mathbb R^n.
	$$
	The Riemannian volume measure is given by $d\mu_A(x)=\sqrt{\det A^{-1}(x)}\,dx$,
	and  the measurable Riemannian distance  coincides with the above $d_A$.
	Moreover, for a smooth function $u$ in $\R^n$,
	its Riemannian gradient is given by $ADu$.
	
	Consequently,
	the local  \( p \)-energy   on the manifold $(\mathbb R^n,A^{-1})$ is
	\[\widetilde{\mathcal{E}}_{A,p}(u)   = \int_{\rn} \vert \sqrt{A} Du \vert^p d\mu_A(x),\]
	where $\vert \sqrt{A} Du \vert$ is the length with respect to metric $A^{-1}$
	of the Riemannian gradient $ADu$.
	It is also natural to ask whether $\widetilde{\mathcal E}_{A,p}(u)$
	can be approximated by nonlocal energies involving the Riemannian
	distance and volume on $(\mathbb R^n,A^{-1})$.
	In particular, does the following identity
	\begin{equation}
		\label{eq:bbm-weighted}
		\lim_{\alpha\to 1^-} (1-\alpha)
		\iint_{\mathbb R^n\times\mathbb R^n}
		\frac{|u(y)-u(x)|^p}
		{d_A(x,y)^{n+\alpha p}}
		\,d\mu_A(y)\,d\mu_A(x)
		= K_{n,p}
		\int_{\mathbb R^n}
		|\sqrt A Du|^p\,d\mu_A(x)
	\end{equation}
	hold for all 	\(u\in W^{1,p}(\mathbb R^n)\)?
	
	Our first main result connects the intrinsic BBM formulas
	\eqref{eq:bbm-volume} and \eqref{eq:bbm-weighted} with the
	Rademacher property for $d_A$.
	Recall that a diffusion $A$ enjoys the  Rademacher   property if
	\begin{equation} \label{rad}
		\lip_{d_A} u= |\sqrt{A} Du|\quad \mbox{almost everywhere}
	\end{equation}
	for all $u\in \lip (\mathbb R^n)$.
	In \cite{KoskelaShanmugalingamZhou2014}, this is also referred to as
	the coincidence of the intrinsic distance and differential structures determined by $A$.
	
	Precisely, we have the following equivalence.
	
	\begin{thm}\label{thm:1.1}
		
		Let $n\ge 1$ and $A$ be a diffusion in $\mathbb R^n$.
		Then the following are equivalent:
		\begin{enumerate}
			\item[(i)]  \eqref{rad} holds for all $u\in \lip(\mathbb R^n)$.
			
			\item[(ii)] For some (equivalently, for every) $p\in[1,\infty)$,
			(1.2) holds for all \(u\in W^{1,p}(\mathbb R^n)\).
			
			\item[(iii)] For some (equivalently, for every) $p\in[1,\infty)$,
			(1.3) holds for all \(u\in W^{1,p}(\mathbb R^n)\).
		\end{enumerate}
		
	\end{thm}
	
	In dimension $n=1$, for any diffusion $A$, the corresponding Rademacher property always holds~\cite[Corollary~1.4]{Radmacher}.
	In dimension $n\ge2$, if a diffusion \(A\) is upper semicontinuous at almost all \(x\in\mathbb R^n\), that is,
	\[
	\limsup_{y\to x}
	\langle A(y)\xi,\xi\rangle
	\le
	\langle A(x)\xi,\xi\rangle \quad \forall \xi\in S^{n-1},
	\]
	then $A$ has the Rademacher property~\cite[Corollary~1.4]{Radmacher}. As a consequence, we have
	\begin{cor}\label{cor:1.2}
		Let $n\ge 1$ and \(A \)  be a diffusion.
		When $n\ge 2$, assume in addition that \(A\) is upper semicontinuous at almost all \(x\in \mathbb R^n\).
		Then    for any $p\in[1,\infty)$, both of (1.2) and
		(1.3) hold  for all \(u\in W^{1,p}(\mathbb R^n)\).
		
	\end{cor}
	
	In dimension $n\ge2$, assume that $A$ is a diffusion which
	fails to be upper semicontinuous
	on a set $E$ of positive measure.
	The examples in \cite[\S3]{KoskelaShanmugalingamZhou2014} show that
	the Rademacher property may hold or fail depending on the geometry of $E$.
	By Theorem~\ref{thm:1.1}, the same is true
	of the two BBM formulas.
	
	\begin{rem} \rm \label{rem:carpet-cantor}
		Let $n\ge 2$ and let $\mathbf a=(a_k)_{k\in\mathbb N}\in\ell^1$
		be such that $(1/a_k)_{k\in\mathbb N}$ is an increasing sequence
		of odd integers greater than one.
		Denote by \( S^{n}_{\mathbf a}\) the generalized Sierpi\'nski carpet associated to $\mathbf a$,
		and by $ C_{\mathbf a}^{(n)} $ the generalized Cantor product associated to $\mathbf a$.
		Both sets are compact and have positive measure and empty interior.
		For $E\in\{S^n_{\mathbf a},C_{\mathbf a}^{(n)}\}$
		and for $\delta\in(0,1)$ write
		\[
		A_{E,\delta}(x)=
		\bigl(1-\delta\mathbf 1_E(x)\bigr)I_n.
		\]
		Observe that  $
		A_{E,\delta}\in\mathcal A_{1/(1-\delta)}(\mathbb R^n)
		$,  and
		\(A_{E,\delta}\) is lower semicontinuous at each point of $\mathbb R^n$,
		but fails to be upper semicontinuous  at  any point of $E$.
		
		(i) If \(A=A_{S^{n}_{\mathbf a},\delta}\), then
		\(d_A\) satisfies \eqref{ass:uniformtangent} at almost every
		\(x\in\mathbb R^n\).
		Consequently, for every \(1\le p<\infty\), both
		\eqref{eq:bbm-volume} and \eqref{eq:bbm-weighted}
		hold for every \(u\in W^{1,p}(\mathbb R^n)\).
		
		(ii) If \(A=A_{C_{\mathbf a}^{(n)},\delta}\), then
		\(d_A\) fails to satisfy \eqref{ass:uniformtangent} at almost every
		\(x\in C_{\mathbf a}^{(n)}\).
		Consequently, for each \(1\le p<\infty\), there exist
		\(u_p,v_p\in W^{1,p}(\mathbb R^n)\) such that
		\eqref{eq:bbm-volume} fails for \(u=u_p\), and
		\eqref{eq:bbm-weighted} fails for \(u=v_p\).
	\end{rem}
	\subsection{The BBM formula on Lipschitz manifolds}
	\label{subsec:bbm-sobolev-manifolds}
	
	We now ask whether the equivalence between \textup{(i)} and
	\textup{(iii)} in Theorem~\ref{thm:1.1} extends to
	Lipschitz manifolds equipped with measurable Riemannian metrics.
	
	Let $M$ be a connected $n$-dimensional Lipschitz manifold equipped
	with a measurable, locally uniformly elliptic Riemannian metric $g$.
	We denote the induced distance and volume measure by $d_g$ and
	$\mu_g$, respectively. Fix a countable atlas
	$\{(U_\alpha,\phi_\alpha)\}_{\alpha\in\Lambda}$ with
	$\phi_\alpha(U_\alpha)=\mathbb R^n$ for every $\alpha\in\Lambda$.
	We write $g_\alpha$ for the coordinate matrix of $g$ in the chart
	$\phi_\alpha$. For the basic definitions, see \cite[Appendix]{Radmacher}.
	
	Write $f_\alpha:=f\circ\phi_\alpha^{-1}$ and denote by
	$\nabla_g f$ the weak Riemannian gradient of $f$
	in the sense of \cite[\S2.1]{Sobolev}.
	Following \cite[\S1]{Sobolev}, for $1\le p<\infty$, we define
	\[
	W^{1,p}_{\mathrm{co}}(M,g,\mu_g)
	:=
	\left\{
	f\in L^p(M,\mu_g)\;\middle|\;
	\begin{aligned}
		& f_\alpha\in W^{1,p}_{\mathrm{loc}}(\mathbb R^n)
		\quad\text{for every }\alpha\in\Lambda,\\
		& |\nabla_g f|_g\in L^p(M,\mu_g)
	\end{aligned}
	\right\}.
	\]
	
	The following theorem shows that the analogue of
	\eqref{eq:bbm-weighted} for compactly supported functions on a
	Lipschitz manifold of at most Euclidean volume growth
	characterizes the Rademacher property.
	
	\begin{thm}\label{thm:manifold-bbm}
		Let $M$ be a connected $n$-dimensional Lipschitz manifold equipped
		with a measurable, locally uniformly elliptic Riemannian metric $g$.
		Assume that there exist $o\in M$ and $C>0$ such that
		\begin{equation}\tag{VG}\label{eq:manifold-volume-growth}
			\mu_g(B_{d_g}(o,R))\le CR^n
			\qquad\text{for every }R\ge1.
		\end{equation}
		Then the following are equivalent.
		\begin{enumerate}
			\item[\textup{(i)}]
			For every $u\in\operatorname{Lip}(M,d_g)$,
			\[
			\operatorname{Lip}_{d_g}u=|\nabla_g u|_g
			\qquad\text{$\mu_g$-almost everywhere on }M.
			\]
			
			\item[\textup{(ii)}]
			For some (equivalently, for every) $p\in[1,\infty)$,
			\begin{equation}\label{eq:bbm-manifold}
				\lim_{\alpha\to1^-}(1-\alpha)
				\iint_{M\times M}
				\frac{|u(y)-u(x)|^p}{d_g(x,y)^{n+\alpha p}}
				\,d\mu_g(y)\,d\mu_g(x)
				=K_{n,p}\int_M|\nabla_g u|_g^p\,d\mu_g
			\end{equation}
			holds for every compactly supported
			$u\in W^{1,p}_{\mathrm{co}}(M,g,\mu_g)$.
		\end{enumerate}
	\end{thm}
	
	In particular, if $M$ is compact, then
	\eqref{eq:manifold-volume-growth} holds automatically
	and the compact support assumption in \textup{(ii)}
	can be omitted.
	
	On compact Riemannian manifolds, Kreuml and
	Mordhorst~\cite{KreumlMordhorst2019} established BBM formulas
	for Sobolev and $\mathrm{BV}$ functions. In the Euclidean setting,
	related results include the extension to $\mathrm{BV}$ functions
	by D\'avila~\cite{Davila2002}, Ponce's study of nonlocal
	functionals and $\Gamma$-convergence~\cite{Ponce2004}, and
	Ludwig's anisotropic formula~\cite{Ludwig2014}. On metric measure
	spaces, nonlocal characterizations of Sobolev and $\mathrm{BV}$
	functions were obtained in~\cite{DiMarinoSquassina2019,LahtiPinamontiZhou2024}.
	The role of tangent spaces and differentiability in identifying
	the limiting energy was studied in~\cite{Gorny2022,Han2024,HanPinamonti2021}.
	For measurable metrics, a further issue is whether the intrinsic
	distance recovers the prescribed gradient structure.
	This issue connects Theorems~\ref{thm:1.1} and~\ref{thm:manifold-bbm}
	with the work of Norris~\cite{Norris1997} on Lipschitz Riemannian
	manifolds and of Koskela and Zhou~\cite{KoskelaZhou2012} on
	Dirichlet forms.
	
	\subsection{Ideas for the proof of Theorem~\ref{thm:1.1}}
	We first recall from \cite{Kirchheim1994} that
	for almost all $x\in\R^n$, there is a norm $N_{A,x}$ on $\R^n$ such that
	\begin{equation}
		\label{eq:intro-general-metric-tangent}
		\lim_{r\to0^+}\sup_{\xi \in S^{n-1}}
		\left|
		\frac{d_A(x,x+r\xi )}r-N_{A,x}(\xi)
		\right|=0.
	\end{equation}
	See Section~\ref{sec:i-ii} for the construction of
	\(N_{A,x}\). Write \(\mathcal B_{N_{A,x}}\) as the unit ball of  \(N_{A,x}\).
	
	With the aid of \eqref{eq:intro-general-metric-tangent} we prove the following, which has its own interests.
	\begin{thm}
		\label{lem:bbm-A} Let $A$ be a diffusion in $\R^n$.
		Let \(1\le p<\infty\).
		For each \(u\in W^{1,p} (\mathbb R^n)\), we have
		\begin{equation}
			\label{eq:general-volume-limit}
			\begin{aligned}
				&\lim_{\alpha\to1^-}(1-\alpha)
				\iint_{\mathbb R^n\times\mathbb R^n}
				\frac{|u(y)-u(x)|^p}
				{d_A(x,y)^{\alpha p}
					|B_{d_A}(x,d_A(x,y))|}
				\,dy\,dx\\
				&\qquad=
				\frac{n+p}{p}
				\int_{\mathbb R^n}
				\mint-_{\mathcal B_{N_{A,x}}}
				|Du(x)\cdot z|^p\,dz\,dx,
			\end{aligned}
		\end{equation}
		and
		\begin{equation}
			\label{eq:general-weighted-limit}
			\begin{aligned}
				&\lim_{\alpha\to1^-}(1-\alpha)
				\iint_{\mathbb R^n\times\mathbb R^n}
				\frac{|u(y)-u(x)|^p}
				{d_A(x,y)^{n+\alpha p}}
				\,d\mu_A(y)\,d\mu_A(x)\\
				&\qquad=
				\frac1p\int_{\mathbb R^n} \sqrt{\det A^{-1}(x)}
				\int_{S^{n-1}}
				\frac{|Du(x)\cdot w|^p}
				{N_{A,x}(w)^{n+p}}
				\,d\sigma(w)\,d\mu_A(x),
			\end{aligned}
		\end{equation}
	\end{thm}
	
	Combining \cite[Theorem~1.3]{Radmacher} with \eqref{eq:intro-general-metric-tangent}, we obtain the following equivalence.
	\begin{thm}\label{thm:intro-rademacher-tangent}
		Let $A$ be a diffusion. The following are equivalent.
		
		\begin{enumerate}
			\item[(i)]
			\eqref{rad} holds for all $u\in \lip(\R^n)$,
			
			\item[(ii)] $N_{A,x}(\xi)=|\sqrt{A^{-1}(x)}\xi|\forall \xi\in\R^n$ for almost all $x\in\R^n$,
			
		\end{enumerate}
		
	\end{thm}
	
	The Rademacher property holds for $A$ if and only if
	\begin{equation}\label{NA-1}
		N_{A,x}(\xi)=|\sqrt{A^{-1}(x)}\,\xi|
		\qquad
		\text{for all }\xi\in\R^n
		\text{ and almost all }x\in\R^n.
	\end{equation}
	
	The following lemma gives two equivalent moment conditions.
	
	\begin{lem} \label{lem:norm-moment-equivalence}
		Fix $1\le p<\infty$. For almost all $x\in\R^n$,
		the following are equivalent:
		
		(i) we have
		\[
		N_{A,x}(\xi)
		=
		|\sqrt{A(x)^{-1}}\,\xi|
		\qquad \forall \xi\in\mathbb R^n.
		\]
		
		(ii)    we have
		\begin{equation}
			\label{eq:volume-pointwise-moments}
			\mint-_{\mathcal B_{N_{A,x}}}|\xi\cdot z|^p\,dz
			=
			\frac{npK_{n,p}}{(n+p)\omega_{n-1}}
			|\sqrt{A(x)}\,\xi|^p\quad\forall \xi\in\R^n
		\end{equation}
		
		(iii) we have
		\begin{align}
			\int_{S^{n-1}}
			\frac{|\xi\cdot w|^p}
			{N_{A,x}(w)^{n+p}}\,d\sigma(w)
			=
			pK_{n,p}\sqrt{\det A(x)}
			|\sqrt{A(x)}\,\xi|^p \quad\forall \xi\in\R^n
		\end{align}
	\end{lem}
	
	Below we use Theorem~\ref{lem:bbm-A} to prove
	Theorem~\ref{thm:1.1}.
	
	We are ready to show   (i)$\Rightarrow$(ii)\&(iii) in Theorem~\ref{thm:1.1}.
	By Theorem~\ref{thm:intro-rademacher-tangent},
	assumption \textup{(i)} implies \eqref{NA-1}.
	From this and \eqref{eq:general-volume-limit}, we obtain
	\eqref{eq:bbm-volume}; from this and
	\eqref{eq:general-weighted-limit}, we obtain
	\eqref{eq:bbm-weighted}.
	
	Finally, we show (ii) or (iii)$\Rightarrow$(i) in
	Theorem~\ref{thm:1.1}.
	We only consider (ii)$\Rightarrow$(i) here.
	The assumption (ii) says that \eqref{eq:bbm-volume} holds.
	We plan to compare \eqref{eq:bbm-volume} and
	\eqref{eq:general-volume-limit} to get
	$N_{A,x}(\xi)=|\sqrt{A^{-1}(x)}\,\xi|$
	for all $\xi\in\R^n$ and almost all $x\in\R^n$.
	To this end, we must choose suitable test functions.
	
	\section{Preliminaries}
	\label{sec:geometric-preliminaries}
	
	We write $B(x,r)$ for the Euclidean ball and $B_d(x,r)$ for the
	ball in a metric space $(X,d)$. We normalize $\mathcal H^n_d$ so
	that it agrees with Lebesgue measure $\mathcal L^n$ when $d$ is
	the Euclidean distance on $\mathbb R^n$.
	For a locally Lipschitz function $u$ on $(X,d)$, we define its
	pointwise Lipschitz constant by
	\begin{equation}\label{pointlip}
		\lip_d u(x)
		:=\limsup_{\substack{y\to x\\y\ne x}}
		\frac{|u(y)-u(x)|}{d(x,y)}.
	\end{equation}
	
	We use the notation of Section~\ref{subsec:bbm-sobolev-manifolds}.
	For the basic notions concerning Lipschitz manifolds and
	measurable Riemannian metrics, we refer to
	\cite[Appendix]{Radmacher} and \cite[\S2.1]{Sobolev}.
	
	Since $g$ is locally uniformly elliptic, for each
	$\alpha\in\Lambda$ and each $m\in\mathbb N$, there exists
	$\lambda_{\alpha,m}\in(0,1]$ such that, for almost every
	$x\in B(0,m)$,
	\begin{equation}\label{ellip}
		\lambda_{\alpha,m}|\xi|^2
		\le \langle g_\alpha(x)\xi,\xi\rangle
		\le \lambda_{\alpha,m}^{-1}|\xi|^2
		\qquad\text{for all }\xi\in\mathbb R^n.
	\end{equation}
	The same inequalities hold with $g_\alpha$ replaced by
	$g_\alpha^{-1}$.
	The Riemannian volume measure $\mu_g$ satisfies
	\begin{equation}\label{riem-vol}
		(\phi_\alpha)_\#(\mu_g|_{U_\alpha})
		=\mu_{g_\alpha}
		=\sqrt{\det g_\alpha}\,\mathcal L^n
		\qquad\text{for every }\alpha\in\Lambda.
	\end{equation}
	
	Let $f:M\to\mathbb R$ be such that
	$f_\alpha:=f\circ\phi_\alpha^{-1}
	\in W^{1,1}_{\mathrm{loc}}(\mathbb R^n)$
	for every $\alpha\in\Lambda$.
	By \cite[(2.10)]{Sobolev}, the weak Riemannian gradient
	$\nabla_g f$ satisfies
	\begin{equation}\label{eq:weak-differential-coordinate-norm}
		|\nabla_g f|_g\bigl(\phi_\alpha^{-1}(x)\bigr)
		=\bigl|g_\alpha(x)^{-1/2}Df_\alpha(x)\bigr|
		\qquad\text{for almost every }x\in\mathbb R^n,
	\end{equation}
	where $Df_\alpha$ denotes the Euclidean weak gradient of $f_\alpha$.
	
	Denote by $\lip_{\loc}(M)$ the collection of all functions
	$u:M\to\mathbb R$ such that
	$u_\alpha\in\lip_{\loc}(\mathbb R^n)$
	for every $\alpha\in\Lambda$.
	For every $p,q\in M$, we define the Riemannian distance
	induced by $g$ by
	\begin{equation}\label{eq:manifold-intrinsic-distance}
		d_g(p,q)
		:=\sup\left\{
		|u(p)-u(q)|:
		u\in\lip_{\loc}(M),\
		|\nabla_g u|_g\le1\quad\mu_g\text{-a.e. on }M
		\right\}.
	\end{equation}
	Similarly, for each $\alpha\in\Lambda$ and every
	$x,y\in\mathbb R^n$, we define
	\begin{equation}\label{eq:coordinate-intrinsic-distance}
		d_{g_\alpha}(x,y)
		:=\sup\left\{
		|u(x)-u(y)|:
		u\in\lip_{\loc}(\mathbb R^n),\
		\bigl|g_\alpha^{-1/2}Du\bigr|\le1
		\quad\text{a.e. in }\mathbb R^n
		\right\}.
	\end{equation}
	We call a measurable symmetric matrix-valued function $A$ on
	$\mathbb R^n$ a \emph{local diffusion} if, for each $m\in\mathbb N$,
	there exists $\lambda_m\in(0,1]$ such that, for almost every
	$x\in B(0,m)$,
	\[
	\lambda_m|\xi|^2
	\le \langle A(x)\xi,\xi\rangle
	\le \lambda_m^{-1}|\xi|^2
	\qquad\text{for all }\xi\in\mathbb R^n.
	\]
	By \eqref{ellip}, $g_\alpha^{-1}$ is a local diffusion
	for every $\alpha\in\Lambda$.
	
	Finally, we recall the constructions of the generalized
	Sierpi\'nski carpet $S_{\mathbf a}^n$ and the generalized
	Cantor product $C_{\mathbf a}^{(n)}$ used in
	Remark~\ref{rem:carpet-cantor}.
	
	\begin{defn}\label{def:generalized-carpet-cantor}
		\normalfont
		Let $n\ge2$ and $\mathbf a=\{a_k\}_{k\in\mathbb N}$,
		where $a_k\in\{1/3,1/5,1/7,\ldots\}$.
		We construct $S_{\mathbf a}^n$ and $C_{\mathbf a}^{(n)}$
		as follows.
		
		\textup{(i)} Set $S_{\mathbf a,0}^n:=[0,1]^n$.
		At step $k\ge1$, subdivide each retained cube from step $k-1$
		into $a_k^{-n}$ congruent closed subcubes with pairwise
		disjoint interiors, and remove the interior of the central
		subcube. Let $S_{\mathbf a,k}^n$ be the union of the retained
		subcubes. The generalized Sierpi\'nski carpet associated
		with $\mathbf a$ is
		\[
		S_{\mathbf a}^n:=\bigcap_{k=0}^{\infty}S_{\mathbf a,k}^n.
		\]
		
		\textup{(ii)} Set $C_{\mathbf a,0}:=[0,1]$.
		At step $k\ge1$, remove from each retained interval $I$
		from step $k-1$ the middle open interval of length $a_k|I|$.
		Let $C_{\mathbf a,k}$ be the union of the retained intervals.
		The generalized Cantor set associated with $\mathbf a$
		and its $n$-fold Cartesian product are
		\[
		C_{\mathbf a}:=\bigcap_{k=0}^{\infty}C_{\mathbf a,k},
		\qquad
		C_{\mathbf a}^{(n)}
		:=\underbrace{C_{\mathbf a}\times\cdots\times C_{\mathbf a}}
		_{n\ \mathrm{times}}.
		\]
	\end{defn}
	
	Both $S_{\mathbf a}^n$ and $C_{\mathbf a}^{(n)}$ are compact
	and have empty interior. Moreover,
	\[
	|S_{\mathbf a}^n|=\prod_{k=1}^{\infty}(1-a_k^n),
	\qquad
	|C_{\mathbf a}^{(n)}|
	=\left(\prod_{k=1}^{\infty}(1-a_k)\right)^n.
	\]
	Consequently,
	\[
	|S_{\mathbf a}^n|>0
	\quad\Longleftrightarrow\quad
	\mathbf a\in\ell^n,
	\qquad
	|C_{\mathbf a}^{(n)}|>0
	\quad\Longleftrightarrow\quad
	\mathbf a\in\ell^1.
	\]
	
	\section{ Equivalence of Rademacher property}
	\label{sec:i-ii}
	
	We always let
	\(A\) be a diffusion  	with ellipticity constant \(L>1\).
	Obviously, we have
	\begin{lem} \label{lem:distance-comparison}
		\[
		L^{-1/2}|x-y|
		\le d_A(x,y)
		\le L^{1/2}|x-y|
		\qquad \forall x,y\in\mathbb R^n.
		\]
		and
		\[\frac{\omega_{n-1}}n L^{-n}r^{n}\le| B_{d_A}(x,r)|\le \frac{\omega_{n-1}}n L^n r^n\]
		and
		\[L^{-2n}\frac{\omega_{n-1}}n r^{n}\le\mu_A ( B_{d_A}(x,r))\le L^{2n}\frac{\omega_{n-1}}n  r^n\]
	\end{lem}
	The following is given by  \cite[Lemma~1, p.~105]{KoskelaShanmugalingamZhou2014}
	\begin{lem}
		For any $u\in\lip (\R^n) $ we have
		$|\sqrt ADu(x)|\le \lip_{d_A}u(x)\quad\mbox{for almost all} \ x\in\R^n.$
	\end{lem}
	
	To prove  (i)$\Leftrightarrow$(ii)
	in Theorem~1.1, first recall  the following  differentiability of Lipschitz maps
	established by \cite[Theorem~2, p.~115]{Kirchheim1994}.
	Here $\ell^\infty(\R^n)$ denotes the space of all functions $u:\R^n\to\R$
	with $$\|u\|_{\ell ^\infty(\R^n)}=\sup_{z\in\R^n}|u(z)|<\infty.$$
	\begin{thm} \label{kirch}
		Assume that  the map
		\(
		F:
		\mathbb R^n
		\longrightarrow \ell^\infty(\mathbb R^n)
		\)  is Lipschitz in the sense that
		$$\|F(y)-F(z)\|_{\ell^\infty(\mathbb R^n) }\le C|y-z|\quad\forall y , z\in\R^n$$
		for some $C>0$.
		Then  for almost all $x\in \R^n$, $F$ is metrically differentiable in the sense that
		$$ D_\xi[F](x)=\lim_{r\to0+}\frac1r\|F(x+r\xi )-F(x)\|_{\ell^\infty(\R^n)}\quad\forall \xi \in\R^n. $$
		Moreover, $D_\xi[F](x)$ is a semi-norm with respect to $\xi\in\mathbb R^n$,
		and
		$$ \|F(z )-F(y)\|_{\ell^\infty(\R^n)}-
		D_{y-z}[F](x)= o(|y-x|+|z-x|).$$
		
	\end{thm}
	
	For the diffusion \(A\), consider the map
	\(
	F_A :
	\mathbb R^n
	\longrightarrow \ell ^\infty(\mathbb R^n)
	\) given by
	$F_A(y)=h_{A,y}$, where
	$$h_{A,y}(z)=d_A(y,z)-d_A(0,z)\quad\forall z\in\R^n.$$
	The triangle inequality  tells that $h_{A,y}\in \ell^\infty(\R^n)$
	with 	\[
	\|h_{A,y}\|_{\ell^\infty(\R^n)}=\sup_{z\in\R^n}| h_{A,y}(z)|= d_A(y,0)\le \sqrt L|y|.
	\]
	For all $y,z\in\mathbb R^n$, the triangle inequality gives
	\[
	\begin{aligned}
		\|F_A(y)-F_A(z)\|_{\ell^\infty(\mathbb R^n)}
		&=\sup_{w\in\mathbb R^n}
		|d_A(y,w)-d_A(z,w)|= d_A(y,z)
		\le \sqrt L\,|y-z|.
	\end{aligned}
	\]
	Thus $F_A$ is $\sqrt L$-Lipschitz. According to Theorem~\ref{kirch},
	for almost all $x\in\R^n$, $F_A$ is
	metrically differentiable. Write
	$$ N_{A,x}(\xi)=D_\xi[F_A](x).$$
	Outside a Borel set $E_{A,0}$ of measure zero, $N_{A,x}(\xi)=\lim_{k\to\infty}k\,d_A(x,x+\xi/k)$. Setting $N_{A,x}(\xi)=|\xi|$ on $E_{A,0}$ makes $(x,\xi)\mapsto N_{A,x}(\xi)$ Borel measurable.
	
	\begin{lem}
		\label{lem:uniform-two-point-estimate}
		Let \(A\) be a diffusion in \(\mathbb R^n\).
		Then, for almost every \(x\in\mathbb R^n\)
		and every \(R>0\),
		\[
		\lim_{r\to0^+}
		\sup_{z,y\in B(x,Rr)}
		\frac{|d_A(z,y)-N_{A,x}(z-y)|}{r}=0.
		\]
	\end{lem}
	
	\begin{proof}
		By Theorem~\ref{kirch}, for almost every
		\(x\in\mathbb R^n\),
		\[
		\|F_A(z)-F_A(y)\|_{\ell^\infty(\mathbb R^n)}
		-N_{A,x}(z-y)
		=o\bigl(|z-x|+|y-x|\bigr)
		\qquad\text{as }z,y\to x.
		\]
		Fix such an \(x\) and \(R>0\).
		Given \(\varepsilon>0\), there exists \(\delta>0\)
		such that
		\[
		\left|
		\|F_A(z)-F_A(y)\|_{\ell^\infty(\mathbb R^n)}
		-N_{A,x}(z-y)
		\right|
		\le\varepsilon\bigl(|z-x|+|y-x|\bigr)
		\]
		whenever \(z,y\in B(x,\delta)\).
		Thus, for \(0<r<\delta/R\),
		\[
		\sup_{z,y\in B(x,Rr)}
		\frac{
			\left|
			\|F_A(z)-F_A(y)\|_{\ell^\infty(\mathbb R^n)}
			-N_{A,x}(z-y)
			\right|
		}{r}
		\le2R\varepsilon.
		\]
		Since \(\varepsilon>0\) is arbitrary, we obtain
		\begin{equation}
			\label{eq:FA-uniform-two-point}
			\lim_{r\to0^+}
			\sup_{z,y\in B(x,Rr)}
			\frac{
				\left|
				\|F_A(z)-F_A(y)\|_{\ell^\infty(\mathbb R^n)}
				-N_{A,x}(z-y)
				\right|
			}{r}=0.
		\end{equation}
		
		To conclude, it suffices to prove
		\[
		\|F_A(z)-F_A(y)\|_{\ell^\infty(\mathbb R^n)}
		=d_A(z,y).
		\]
		Indeed, by the definition of \(F_A\) and the
		triangle inequality,
		\[
		\begin{aligned}
			\|F_A(z)-F_A(y)\|_{\ell^\infty(\mathbb R^n)}
			&=\sup_{w\in\mathbb R^n}
			|h_{A,z}(w)-h_{A,y}(w)|\\
			&=\sup_{w\in\mathbb R^n}
			|d_A(z,w)-d_A(y,w)|\\
			&\le d_A(z,y).
		\end{aligned}
		\]
		On the other hand, taking \(w=y\) gives
		\[
		\|F_A(z)-F_A(y)\|_{\ell^\infty(\mathbb R^n)}
		\ge |d_A(z,y)-d_A(y,y)|
		=d_A(z,y).
		\]
		Thus the identity holds.
		Substituting it into \eqref{eq:FA-uniform-two-point}
		proves the desired limit.
	\end{proof}
	
	The following result follows from
	\cite[Lemma~4.4]{Radmacher}.
	
	\begin{lem}	\label{lem:metric-differential-general-1}
		For almost all $x\in \mathbb R^n$,
		$N_{A,x}$  is a norm on $\R^n$ with
		$$    (\sqrt{L})^{-1}|\xi|\le  N_{A,x}(\xi)\le \sqrt L|\xi |\quad\forall \xi\in\R^n $$
		and moreover,
		\begin{equation}
			\label{eq:general-metric-tangent}
			\lim_{r\to0^+}\sup_{\xi \in S^{n-1}}
			\left|
			\frac{d_A(x,x+r\xi )}r-N_{A,x}(\xi)
			\right|=0.
		\end{equation}
	\end{lem}
	
	Write
	$\mathcal B_{N_{A,x}}$  as the corresponding unit ball,
	that is, $$\mathcal B_ {N_{A,x}}=\{z\in\R^n|  N_{A,x}(z)<1\}.$$
	
	\begin{lem}
		\label{lem:metric-differential-general}
		There exists a null set \(E\subset\mathbb R^n\)
		such that, for every \(x\in\mathbb R^n\setminus E\),
		we have
		\begin{equation}
			\label{eq:general-norm-comparison}
			N_{A,x}(\xi)
			\le|\sqrt{A(x)^{-1}}\,\xi|
			\qquad(\xi\in\mathbb R^n).
		\end{equation}
		Moreover,
		\begin{equation}
			\label{eq:general-ball-volume}
			\lim_{r\to0^+}
			\frac{|B_{d_A}(x,r)|}{r^n}
			=
			|\mathcal B_{N_{A,x}}|.
		\end{equation}
	\end{lem}
	
	\begin{proof}
		The assertion \eqref{eq:general-norm-comparison}
		follows from \cite[Lemma~4.5]{Radmacher}.
		Let \(E\subset\mathbb R^n\) be a null set outside
		which these assertions and the conclusions of
		Lemma~\ref{lem:metric-differential-general-1} hold.
		We prove \eqref{eq:general-ball-volume}.
		
		Given any \(x\in\mathbb R^n\setminus E\),
		for each \(\eta\in(0,1)\) there exists \(\delta>0\)
		such that
		\[
		(1-\eta)N_{A,x}(h)
		\le d_A(x,x+h)
		\le(1+\eta)N_{A,x}(h)
		\qquad\text{whenever }|h|<\delta.
		\]
		Thus, if \(0<r<(1-\eta)\delta/\sqrt L\), we have
		\[
		x+\frac{r}{1+\eta}\mathcal B_{N_{A,x}}=B_{N_{A,x}}(x, \frac r{1+\eta})
		\subset B_{d_A}(x,r) \subset B_{N_{A,x}}(x, \frac r{1-\eta})=
		x+\frac{r}{1-\eta}\mathcal B_{N_{A,x}}.
		\]
		and hence
		\[
		\left(\frac{r}{1+\eta}\right)^n
		|\mathcal B_{N_{A,x}}|
		\le |B_{d_A}(x,r)|
		\le
		\left(\frac{r}{1-\eta}\right)^n
		|\mathcal B_{N_{A,x}}|.
		\]
		This gives the desired
		\eqref{eq:general-ball-volume}.
	\end{proof}
	
	Finally, combining \cite[Theorem~1.3]{Radmacher} with \eqref{eq:general-metric-tangent}, we obtain the following equivalences.
	\begin{thm}\label{thm:rademacher-equivalence} Let $A$ be a diffusion. The following are equivalent:
		
		\begin{enumerate}
			\item[(i)]
			\eqref{rad} holds for all $u\in \lip(\R^n)$,
			
			\item[(ii)] For almost every $x\in\R^n$, $N_{A,x}(\xi)=|\sqrt{A(x)^{-1}}\,\xi|$ for every $\xi\in\R^n$.
			
			\item[(iii)]   at almost all $x\in\mathbb R^n$,
			\begin{equation}	 \label{ass:uniformtangent}
				\lim_{r\to0^+}
				\sup_{\xi\in S^{n-1}}
				\left|
				\frac{d_A(x,x+r\xi)}{r}
				-
				|\sqrt {A(x)^{-1 }}\xi|
				\right|
				=0
			\end{equation}
		\end{enumerate}
		
	\end{thm}
	
	\section{Proof of Theorem~\ref{thm:1.1}}
	\label{sec:bbm-rademacher}
	
	\subsection{Proof of Theorem~\ref{lem:bbm-A}}
	\label{subsec:bbm-general-limits}
	
	Given any $\alpha\in(1/2,1)$, for $u\in W^{1,p}(\R^n)$ write
	\begin{align*}
		\mathcal F_\alpha(u):=& (1-\alpha)
		\iint_{\mathbb R^n\times\mathbb R^n}
		\frac{|u(y)-u(x)|^p}
		{d_A(x,y)^{\alpha p}
			|B_{d_A}(x,d_A(x,y))|}
		\,dy\,dx
	\end{align*}
	and
	$$\mathcal F(u) =
	\frac{n+p}{p}
	\int_{\mathbb R^n}
	\mint-_{\mathcal B_{N_{A,x}}}
	|Du(x)\cdot z|^p\,dz\,dx.$$
	\begin{lem}
		Let \(1\le p<\infty\).
		There exists a constant \(C=C(n,p,L)>0\) such that,
		for every \(\alpha\in(1/2,1)\) and
		\(u\in W^{1,p}(\R^n)\),
		\begin{equation}\label{zz-1}
			\mathcal F_\alpha(u)+\mathcal F(u)
			\le C\|u\|_{W^{1,p}(\R^n)}^p<\infty.
		\end{equation}
	\end{lem}
	Indeed,
	for any $h\in\R^n$ one has
	\[
	\|u(\cdot+h)-u\|_{L^p(\R^n)}
	\le |h|\|Du\|_{L^p(\R^n)}
	\qquad\mbox{and}\
	\|u(\cdot+h)-u\|_{L^p(\R^n)}
	\le2\|u\|_{L^p(\R^n)}.
	\]
	Note that
	$$ d_A(x,y)^{\alpha p}
	|B_{d_A}(x,d_A(x,y))|\ge C|x-y|^{n+\alpha p}
	\quad\forall x,y\in\R^n.$$
	We obtain \[
	\begin{aligned}
		\mathcal F_\alpha(u)
		&\le
		C(1-\alpha)
		\int_{\mathbb R^n}
		\frac{\|u(\cdot+h)-u\|_{L^p}^p}
		{|h|^{n+\alpha p}}\,dh\\
		&\le
		C(1-\alpha)\|Du\|_{L^p}^p
		\int_{|h|<1}|h|^{-n+p(1-\alpha)}\,dh +
		C(1-\alpha)\|u\|_{L^p}^p
		\int_{|h|\ge1}|h|^{-n-\alpha p}\,dh\\
		&\le
		C\left(
		\|Du\|_{L^p}^p+
		\frac{1-\alpha}{\alpha}\|u\|_{L^p}^p
		\right)\\
		&\le C\|u\|_{W^{1,p}}^p.
	\end{aligned}
	\]
	Moreover, by Lemma~\ref{lem:metric-differential-general-1},
	\(\mathcal B_{N_{A,x}}\subset B(0,\sqrt L)\)
	for almost all \(x\in\R^n\). Hence
	\[
	\begin{aligned}
		\mathcal F(u)
		&=\frac{n+p}{p}
		\int_{\R^n}
		\mint-_{\mathcal B_{N_{A,x}}}
		|Du(x)\cdot z|^p\,dz\,dx\\
		&\le\frac{n+p}{p}L^{p/2}\|Du\|_{L^p(\R^n)}^p\\
		&\le C\|u\|_{W^{1,p}(\R^n)}^p.
	\end{aligned}
	\]
	
	\begin{lem}
		\label{lem:bbm-tangent-limits}
		Let \(1\le p<\infty\).
		For every \(u\in C_c^\infty (\mathbb R^n)\), we have  \eqref{eq:general-volume-limit}.
	\end{lem}
	
	\begin{proof}
		
		Given any
		\(u\in C_c^\infty(\mathbb R^n)\), write
		\begin{align*}
			\mathcal F_\alpha(u)
			=  &\int_{\mathbb R^n}
			\bigl[I_1^\alpha(x)+I_2^\alpha(x)\bigr]\,dx,
		\end{align*}
		where
		\[
		I_1^\alpha(x)
		:=
		(1-\alpha)\int_{|h|<1}
		\frac{|u(x+h)-u(x)|^p}
		{d_A(x,x+h)^{\alpha p}
			|B_{d_A}(x,d_A(x,x+h))|}
		\,dh,
		\]
		and
		\[
		I_2^\alpha(x)
		:=
		(1-\alpha)\int_{|h|\ge1}
		\frac{|u(x+h)-u(x)|^p}
		{d_A(x,x+h)^{\alpha p}
			|B_{d_A}(x,d_A(x,x+h))|}
		\,dh.
		\]
		
		It is easy to see that
		\[\lim_{\alpha\to1-}\int_{\mathbb R^n}I_2^\alpha(x)\,dx=0.\]
		Indeed, observe that
		\begin{equation}\label{kerbou}
			\frac1{
				d_A(x,y)^{\alpha p}
				|B_{d_A}(x,d_A(x,y))|
			}
			\le C|x-y|^{-n-\alpha p} \quad x,y\in\mathbb R^n,\quad x\ne y.
		\end{equation}
		and
		\[
		|a-b|^p\le2^{p-1}(|a|^p+|b|^p)\quad\forall a,b\in\mathbb R.
		\]
		By Tonelli's theorem, we obtain
		\[
		\begin{aligned}
			\int_{\mathbb R^n}I_2^\alpha(x)\,dx
			&\le
			C(1-\alpha)
			\int_{\mathbb R^n}\int_{|h|\ge1}
			\frac{|u(x+h)-u(x)|^p}
			{|h|^{n+\alpha p}}
			\,dh\,dx\\
			&\le
			2^pC(1-\alpha)
			\|u\|_{L^p(\mathbb R^n)}^p
			\int_{|h|\ge1}|h|^{-n-\alpha p}\,dh\\
			&=
			\frac{2^pC\omega_{n-1}}{\alpha p}
			(1-\alpha)\|u\|_{L^p(\mathbb R^n)}^p,	\end{aligned}
		\]
		which converges to $0$ as $\alpha\to1$.
		
		It remains to prove   \begin{equation}
			\label{yy-0}\lim_{\alpha\to1-}\int_{\mathbb R^n}I_1^\alpha(x)\,dx = \mathcal F(u).
		\end{equation}
		It then suffices to  show   \begin{equation}
			\label{yy-1}\lim_{\alpha\to1-} I_1^\alpha(x)=
			\frac{n+p}{p}
			\mint-_{\mathcal B_{N_{A,x}}}
			|Du(x)\cdot z|^p\,dz \quad\mbox{ for almost all}\ x\in\R^n
		\end{equation}
		Indeed,  recall that $u\in C_c^\infty$ and write 	\[
		K:=\{z\in\mathbb R^n,\dist(z,\operatorname{supp}u)\le 1\},
		\]
		which is a compact subset of $\mathbb R^n$.
		We claim that
		\[
		0\le I_1^\alpha(x)
		\le
		\frac{C\omega_{n-1}}p
		\|Du\|_{L^\infty}^p\mathbf1_K(x).
		\]
		If this claim holds,  by the Lebesgue dominated convergence,  we deduce \eqref{yy-0} from \eqref{yy-1}.
		Indeed, if \(x\in\mathbb R^n\setminus K\), then \(u(x)=u(x+h)=0\)
		for every \(|h|<1\), and hence \(I_1^\alpha(x)=0\).
		For \(x\in K\), the mean value theorem gives
		\[
		|u(x+h)-u(x)|
		\le\|Du\|_{L^\infty(\mathbb R^n)}|h|\quad \forall  h\in\mathbb R^n.
		\]
		By \eqref{kerbou}	we obtain
		\[
		\begin{aligned}
			I_1^\alpha(x)
			&\le
			C(1-\alpha)\|Du\|_{L^\infty}^p
			\int_{|h|<1}|h|^{-n+p(1-\alpha)}\,dh\\
			&=
			C\omega_{n-1}(1-\alpha)\|Du\|_{L^\infty}^p
			\int_0^1r^{p(1-\alpha)-1}\,dr\\
			&=
			\frac{C\omega_{n-1}}p\|Du\|_{L^\infty}^p
		\end{aligned}
		\] as desired.
		
		We prove \eqref{yy-1} in four steps.
		
		\textbf{Step 1.} For any $x\in\R^n$ writing \(h=rw\) in polar coordinates we obtain
		\[
		I_1^\alpha(x)
		=
		(1-\alpha)\int_0^1r^{p(1-\alpha)-1}
		\int_{S^{n-1}}G_\alpha(r,w)\,d\sigma(w)\,dr,
		\]
		where
		\[
		G_\alpha(r,w)
		:=
		\frac{
			\left|\dfrac{u(x+rw)-u(x)}r\right|^p
		}
		{
			\left(\dfrac{d_A(x,x+rw)}r\right)^{\alpha p}
			\dfrac{|B_{d_A}(x,d_A(x,x+rw))|}{r^n}
		}.
		\]
		Note that
		\[
		0\le G_\alpha(r,w)\le C\|Du\|_{L^\infty}^p
		\]
		uniformly for \(0<r<1\), \(w\in S^{n-1}\), and
		\(\alpha\in[1/2,1)\).
		
		\textbf{Step 2.} We claim that for almost all $x\in\R^n$,  as  \(r\to0^+\)  we obtain
		\begin{equation}\label{yy-2}
			G_\alpha(r,w)\longrightarrow
			G_\alpha^0(w)
			:=
			\frac{|Du(x)\cdot w|^p}
			{|\mathcal B_{N_{A,x}}|
				N_{A,x}(w)^{n+\alpha p}} \mbox{uniformly in $S^{n-1}$ and in $\alpha\in[1/2,1)$. }
		\end{equation}
		Indeed, recall that
		\eqref{eq:general-metric-tangent} and
		\eqref{eq:general-ball-volume} hold for almost all $x\in\R^n$.
		Fix arbitrary such point $x.$
		By  \eqref{eq:general-metric-tangent}, 	as \(r\to0^+\) one has
		\[
		\begin{aligned}
			\frac{d_A(x,x+rw)}r  \to N_{A,x}(w)
		\end{aligned}
		\]uniformly in \(w\in S^{n-1}\).
		This together with
		\eqref{eq:general-ball-volume}  implies that, as \(r\to0^+\),
		\[
		\begin{aligned}
			\frac{|B_{d_A}(x,d_A(x,x+rw))|}{r^n}
			&=
			\frac{|B_{d_A}(x,d_A(x,x+rw))|}
			{d_A(x,x+rw)^n}
			\left(\frac{d_A(x,x+rw)}r\right)^n\\
			&\longrightarrow
			|\mathcal B_{N_{A,x}}|N_{A,x}(w)^n
		\end{aligned}
		\]
		uniformly in \(w\in S^{n-1}\). Here,  since $d_A(x,x+rw)\le\sqrt L\,r$, we have
		$d_A(x,x+rw)\to0$ uniformly in $w\in S^{n-1}$ as $r\to0$.
		Note  that  the differentiability of  $u$  at $x$ yields that,  as \(r\to0^+\),
		\[
		\frac{u(x+rw)-u(x)}r
		\longrightarrow Du(x)\cdot w
		\]
		uniformly in \(w\in S^{n-1}\).  Thus
		\eqref {yy-2} follows.
		
		\textbf{Step 3.}  Below we use the claim \eqref{yy-2} to prove \begin{equation}\label{yy-3}
			\lim_{\alpha\to1^-}
			I_1^\alpha(x)=
			\lim_{\alpha\to1^-}  \frac1p
			\int_{S^{n-1}}G_\alpha^0(w)\,d\sigma(w).
		\end{equation}
		
		To see \eqref{yy-3}, fix \(\eta>0\). By claim \eqref{yy-2},
		there is an \(\rho\in(0,1)\) such that
		\[
		|G_\alpha(r,w)-G_\alpha^0(w)|\le\eta
		\]
		uniformly in  \(0<r<\rho\), \(w\in S^{n-1}\), and
		\(\alpha\in[1/2,1)\).
		Since
		\[
		(1-\alpha)\int_0^1r^{p(1-\alpha)-1}\,dr=\frac1p,
		\]
		we have
		\[
		\begin{aligned}
			&\left|
			I_1^\alpha(x)
			-\frac1p
			\int_{S^{n-1}}G_\alpha^0(w)\,d\sigma(w)
			\right|\\
			&\qquad\le
			(1-\alpha)\int_0^1r^{p(1-\alpha)-1}
			\int_{S^{n-1}}
			|G_\alpha(r,w)-G_\alpha^0(w)|
			\,d\sigma(w)\,dr\\
			&\qquad\le
			\eta\omega_{n-1}(1-\alpha)
			\int_0^\rho r^{p(1-\alpha)-1}\,dr +
			C\|Du\|_{L^\infty}^p(1-\alpha)
			\int_\rho^1r^{p(1-\alpha)-1}\,dr\\
			&\qquad=
			\frac{\eta\omega_{n-1}}p
			\rho^{p(1-\alpha)}
			+
			\frac Cp\|Du\|_{L^\infty}^p
			\bigl(1-\rho^{p(1-\alpha)}\bigr).
		\end{aligned}
		\]
		Keeping \(\rho\) fixed and letting \(\alpha\to1^-\),
		we obtain
		\[
		\limsup_{\alpha\to1^-}
		\left|
		I_1^\alpha(x)
		-\frac1p
		\int_{S^{n-1}}G_\alpha^0(w)\,d\sigma(w)
		\right|
		\le\frac{\eta\omega_{n-1}}p.
		\]
		Since \(\eta>0\) is arbitrary,  \eqref{yy-3} follows.
		
		\medskip
		\noindent
		\textbf{Step 4.} By \textbf{Step 3},
		\begin{align*}
			\lim_{\alpha\to1^-}
			I_1^\alpha(x)&=
			\lim_{\alpha\to1^-}\frac1p
			\int_{S^{n-1}}G_\alpha^0(w)\,d\sigma(w)\\
			&= \frac1p
			\int_{S^{n-1}}\lim_{\alpha\to1^-}G_\alpha^0(w) d\sigma(w)\\
			&=\frac1p
			\int_{S^{n-1}} \frac{|Du(x)\cdot w|^p}
			{|\mathcal B_{N_{A,x}}|
				N_{A,x}(w)^{n+  p}} d\sigma(w)
		\end{align*}
		which gives \eqref{yy-1} as desired.
		By the homogeneity of \(N_{A,x}\), polar coordinates give
		\begin{equation}
			\label{eq:norm-ball-polar-identity}
			\begin{aligned}
				\int_{\mathcal B_{N_{A,x}}}|\xi\cdot z|^p\,dz
				&=
				\int_{S^{n-1}}|\xi\cdot w|^p
				\int_0^{1/N_{A,x}(w)}
				r^{n+p-1}\,dr\,d\sigma(w)\\
				&=
				\frac1{n+p}
				\int_{S^{n-1}}
				\frac{|\xi\cdot w|^p}
				{N_{A,x}(w)^{n+p}}
				\,d\sigma(w).
			\end{aligned}
		\end{equation}
		This identity holds for almost every \(x\) and every
		\(\xi\in\mathbb R^n\).
		Applying \eqref{eq:norm-ball-polar-identity}
		with \(\xi=Du(x)\), we obtain \eqref{yy-1},
		which completes the proof.
	\end{proof}
	
	For $\alpha\in[1/2,1)$ and $u\in W^{1,p}(\mathbb R^n)$, write
	\begin{align*}
		\widetilde{\mathcal F}_\alpha(u):=& (1-\alpha)
		\iint_{\mathbb R^n\times\mathbb R^n}
		\frac{|u(y)-u(x)|^p}
		{d_A(x,y)^{n+\alpha p} }
		\,d\mu_A(y)\,d\mu_A(x)
	\end{align*}
	and
	$$\widetilde{\mathcal F}(u)=\frac{1}p \int_{\R^n}
	\sqrt{\det A^{-1}(x)}\int_{S^{n-1}}
	\frac{|Du(x)\cdot w|^p}
	{N_{A,x}(w)^{n+p}}
	\,d\sigma(w)\,d\mu_A(x) . $$
	By uniform ellipticity, the bounds on $N_{A,x}$ and the argument for \eqref{zz-1}, we also have
	\begin{equation*} \widetilde{\mathcal F}_\alpha(u)+\widetilde{\mathcal F}(u)\le C\|u\|_{W^{1,p}(\R^n)}^p<\infty.
	\end{equation*}
	
	\begin{lem} 	\label{lem:bbm-weighted-tangent-limits}
		Let $1\le p<\infty$.
		For every \(u\in C_c^\infty(\R^n)\), we have \eqref{eq:general-weighted-limit}.
		
	\end{lem}
	
	\begin{proof}
		Given any
		\(u\in C_c^\infty(\mathbb R^n)\), write
		\begin{align*}
			\widetilde{\mathcal F}_\alpha(u)
			=  &\int_{\mathbb R^n}
			\bigl[\widetilde I_1^\alpha(x)+\widetilde I_2^\alpha(x)\bigr]\,d\mu_A(x)
		\end{align*}
		where
		\[
		\widetilde I_1^\alpha(x)
		:=
		(1-\alpha)\int_{|h|<1}
		\frac{|u(x+h)-u(x)|^p}
		{d_A(x,x+h)^{n+\alpha p} } \,d\mu_A(x+h)
		\]
		and
		\[
		\widetilde I_2^\alpha(x)
		:=
		(1-\alpha)\int_{|h|\ge1}
		\frac{|u(x+h)-u(x)|^p}
		{d_A(x,x+h)^{n+\alpha p}
		}
		\,d\mu_A(x+h)
		\]
		
		For $i=1,2$, observe that
		\[
		\widetilde I_i^\alpha(x)
		\le C(n,L)I_i^\alpha(x).
		\]
		Thus $$\lim_{\alpha\to1}\int_{\R^n }\widetilde I_2^\alpha(x)\,d\mu_A(x)=0.$$
		It then suffices to prove that, for almost every \(x\in\mathbb R^n\),
		\begin{equation}
			\label{eq:pointwise-weighted-limit}
			\lim_{\alpha\to1^-}\widetilde I_1^\alpha(x)
			=
			\frac1p  q(x)
			\int_{S^{n-1}}
			\frac{|Du(x)\cdot w|^p}
			{N_{A,x}(w)^{n+p}}
			\,d\sigma(w).
		\end{equation}
		where and below write  $q(x)=\sqrt{\det A^{-1}(x)}$.
		
		Fix a point \(x\) which is a Lebesgue point of \(q\)
		and at which \eqref{eq:general-metric-tangent} holds.
		Write
		\[
		\widehat I_1^\alpha(x)
		:=
		(1-\alpha)\int_{|h|<1}
		\frac{|u(x+h)-u(x)|^p}
		{d_A(x,x+h)^{n+\alpha p} } \,dh
		\]
		We claim
		\begin{equation}\label{zz-3}
			\lim_{\alpha\to1^-}\bigl[\widetilde I_1^\alpha(x)-q(x)\widehat I_1^\alpha(x)\bigr]=0.
		\end{equation}
		To see this, note that
		\begin{align*}
			&\left|
			\widetilde I_1^\alpha(x)-q(x)\widehat I_1^\alpha(x)
			\right|\\
			&\le
			(1-\alpha)\int_{|h|<1}
			\frac{|u(x+h)-u(x)|^p}
			{d_A(x,x+h)^{n+\alpha p}}
			|q(x+h)-q(x)|\,dh\\
			&\le
			C(1-\alpha)\|Du\|_{L^\infty(\mathbb R^n)}^p
			\int_{|h|<1}
			|h|^{p(1-\alpha)-n}|q(x+h)-q(x)|\,dh\\
			&\le
			C(1-\alpha)\|Du\|_{L^\infty(\mathbb R^n)}^p
			\sum_{k=0}^\infty
			2^{-k(1-\alpha)}2^{kn}
			\int_{|h|<2^{-k}}|q(x+h)-q(x)|\,dh.
		\end{align*}
		If $x$ is a Lebesgue point of $q$,
		for any $\epsilon>0$, then  there is a $k_0>0$ such that
		for all $k\ge k_0$, then
		$$
		2^{kn} \int_{  |h|<  2^{-k}} |q(x+h)-q(x)| dh \le \epsilon.$$
		Thus
		\begin{align*}
			\left|\widetilde I_1^\alpha(x)-q(x)\widehat I_1^\alpha(x)\right|
			&\le C(1-\alpha)\|Du\|_{L^\infty(\R^n)}^p
			\left[
			\sum_{k=0}^{k_0-1}2^{-k(1-\alpha)}
			+\epsilon\sum_{k=k_0}^\infty2^{-k(1-\alpha)}
			\right]\\
			&\le C\|Du\|_{L^\infty(\R^n)}^p
			\bigl[(1-\alpha)k_0+\epsilon\bigr].
		\end{align*}
		which gives \eqref{zz-3}.
		
		Thanks to \eqref{zz-3}, the proof of
		\eqref{eq:pointwise-weighted-limit} is reduced to proving
		\begin{equation}
			\label{eq:pointwise-frozen-weighted-limit}
			\lim_{\alpha\to1^-}\widehat I_1^\alpha(x)
			=
			\frac1p
			\int_{S^{n-1}}
			\frac{|Du(x)\cdot w|^p}
			{N_{A,x}(w)^{n+p}}
			\,d\sigma(w).
		\end{equation}
		
		Writing \(h=rw\) gives
		\[
		\begin{aligned}
			\widehat I_1^\alpha(x)=
			(1-\alpha)\int_0^1r^{p(1-\alpha)-1}
			\int_{S^{n-1}}H_\alpha(r,w)\,d\sigma(w)\,dr,
		\end{aligned}
		\]
		where
		\[
		H_\alpha(r,w)
		:=
		\frac{
			\left|\dfrac{u(x+rw)-u(x)}r\right|^p
		}
		{
			\left(\dfrac{d_A(x,x+rw)}r\right)^{n+\alpha p}
		}.
		\]
		For almost all $x\in \R^n$, we have
		\eqref{eq:general-metric-tangent} holds.
		Note that
		\[
		H_\alpha(r,w)\longrightarrow
		H_\alpha^0(w)
		:=
		\frac{|Du(x)\cdot w|^p}
		{N_{A,x}(w)^{n+\alpha p}}
		\]
		uniformly in \(w\) and \(\alpha\in[1/2,1)\)
		as \(r\to0^+\).
		Arguing as in \textbf{Steps 2--4} of the proof of
		Lemma~\ref{lem:bbm-tangent-limits}, we obtain
		\eqref{eq:pointwise-frozen-weighted-limit}.
		
	\end{proof}
	
	\begin{proof}[Proof of Theorem~\ref{lem:bbm-A}]
		We only prove \eqref{eq:general-volume-limit}
		for all \(u\in W^{1,p}(\mathbb R^n)\).
		The proof of \eqref{eq:general-weighted-limit}
		is similar, and we omit the details.
		
		Given any \(u\in W^{1,p}(\mathbb R^n)\), choose \(u_j\in C_c^\infty(\mathbb R^n)\) 	such that
		\(
		u_j\longrightarrow u
		\quad\text{in }W^{1,p}(\mathbb R^n).
		\)
		By the triangle inequality and Minkowski's inequality for  \(\mathcal F_\alpha\) and
		\(\mathcal F \), we have
		\[
		\begin{aligned}
			&\left|
			{\mathcal F}_\alpha(u)^{1/p}
			-
			{ \mathcal F}(u)^{1/p}
			\right|\\
			&\qquad\le
			\left|  { \mathcal F}_\alpha(u)^{1/p}	-
			{ \mathcal F}_\alpha(u_j)^{1/p}
			\right| +
			\left|
			{\mathcal F}_\alpha(u_j)^{1/p}
			-
			{\mathcal F}(u_j)^{1/p}
			\right| +
			\left|
			{ \mathcal F}(u_j)^{1/p}
			-
			{ \mathcal F}(u)^{1/p}
			\right|\\
			&\qquad\le  { \mathcal F}_\alpha (u-u_j)^{1/p}+
			\left|
			{ \mathcal F}_\alpha(u_j)^{1/p}
			-
			{ \mathcal F}  (u_j)^{1/p}
			\right| +{ \mathcal F}  (u-u_j)^{1/p}.
		\end{aligned}
		\]
		By \eqref{zz-1} one has
		\[
		\begin{aligned}
			&\left|
			{\mathcal F}_\alpha(u)^{1/p}
			-
			{ \mathcal F}(u)^{1/p}
			\right| \le
			C\|u-u_j\|_{W^{1,p}(\R^n)}
			+
			\left|
			\mathcal F_\alpha(u_j)^{1/p}
			-
			\mathcal F(u_j)^{1/p}\right|
		\end{aligned}
		\]
		
		For each \(j\), Lemma~\ref{lem:bbm-tangent-limits} gives
		\[
		\begin{aligned}
			&\limsup_{\alpha\to1^-}
			\left|
			\mathcal F_\alpha(u)^{1/p}
			-
			\mathcal F(u)^{1/p}
			\right| \le
			C\|u-u_j\|_{W^{1,p}(\R^n)}.
		\end{aligned}
		\]
		Letting \(j\to\infty\) yields
		\(
		\lim_{\alpha\to1^-}
		\mathcal F_\alpha(u)^{1/p}
		=
		\mathcal F(u)^{1/p}
		\) as desired.
		
	\end{proof}
	\begin{rem}\label{rem:localized-weighted-bbm}
		\normalfont
		The identity \eqref{eq:general-weighted-limit} remains valid
		when the outer integrals on both sides are restricted to
		an arbitrary Borel set $E\subset\mathbb R^n$.
		More precisely, for every $u\in W^{1,p}(\mathbb R^n)$,
		\begin{equation}\label{eq:localized-weighted-bbm}
			\begin{aligned}
				&\lim_{\alpha\to1^-}(1-\alpha)
				\int_E\int_{\mathbb R^n}
				\frac{|u(y)-u(x)|^p}
				{d_A(x,y)^{n+\alpha p}}
				\,d\mu_A(y)\,d\mu_A(x)\\
				&\qquad=
				\frac1p\int_E\sqrt{\det A^{-1}(x)}
				\int_{S^{n-1}}
				\frac{|Du(x)\cdot w|^p}
				{N_{A,x}(w)^{n+p}}
				\,d\sigma(w)\,d\mu_A(x).
			\end{aligned}
		\end{equation}
		
		Indeed, for $u\in C_c^\infty(\mathbb R^n)$, applying
		Fatou's lemma and \eqref{eq:pointwise-weighted-limit}
		on $E$ and $\mathbb R^n\setminus E$, respectively, we
		obtain the corresponding lower bounds. Together with
		\eqref{eq:general-weighted-limit}, these yield
		\eqref{eq:localized-weighted-bbm}.
		
		For general $u\in W^{1,p}(\mathbb R^n)$, the same
		approximation argument as in the proof of
		Theorem~\ref{lem:bbm-A} applies, since restricting
		the outer integrals to $E$ can only decrease the
		corresponding energies.
	\end{rem}
	
	\begin{prop}\label{prop:symmetric-kernels}
		Let \(A\) be a diffusion in \(\mathbb R^n\), and let
		\(1\le p<\infty\).
		For every \(u\in W^{1,p}(\mathbb R^n)\), we have
		\begin{equation}
			\label{eq:general-symmetric-volume-limit}
			\begin{aligned}
				&\lim_{\alpha\to1^-}(1-\alpha)
				\iint_{\mathbb R^n\times\mathbb R^n}
				\frac{|u(y)-u(x)|^p}
				{d_A(x,y)^{\alpha p}V_A(x,y)}
				\,dy\,dx\\
				&\qquad=
				\frac{n+p}{p}
				\int_{\mathbb R^n}
				\mint-_{\mathcal B_{N_{A,x}}}
				|Du(x)\cdot z|^p\,dz\,dx,
			\end{aligned}
		\end{equation}
		where \(V_A(x,y)\) is given by either of the following:
		\begin{enumerate}
			\item[\textup{(i)}]
			\[
			V_A(x,y)
			=
			\left|B_{d_A}\bigl(c_{xy},d_A(x,y)\bigr)\right|,
			\]
			where
			\(c:\mathbb R^n\times\mathbb R^n\to\mathbb R^n\)
			is a Borel measurable map such that, for every
			\(x,y\in\mathbb R^n\), \(c_{xy}=c_{yx}\) and
			\(c_{xy}\) is the midpoint of some \(d_A\)-geodesic
			joining \(x\) and \(y\).
			
			\item[\textup{(ii)}]
			\[
			V_A(x,y)
			=
			\frac12\left[
			\left|B_{d_A}\bigl(x,d_A(x,y)\bigr)\right|
			+
			\left|B_{d_A}\bigl(y,d_A(x,y)\bigr)\right|
			\right].
			\]
		\end{enumerate}
	\end{prop}
	
	\begin{proof}[Proof of Proposition~\ref{prop:symmetric-kernels}]
		It suffices to prove that, for almost every
		\(x\in\mathbb R^n\),
		\begin{equation}
			\label{eq:symmetric-ball-volume}
			\lim_{r\to0^+}\sup_{w\in S^{n-1}}
			\left|
			\frac{V_A(x,x+rw)}{r^n}
			-
			|\mathcal B_{N_{A,x}}|N_{A,x}(w)^n
			\right|=0.
		\end{equation}
		Once \eqref{eq:symmetric-ball-volume} is established,
		the rest of the proof is analogous to that of
		Theorem~\ref{lem:bbm-A}.
		
		Fix a point \(x\) at which
		\eqref{eq:general-ball-volume} and the conclusions of
		Lemmas~\ref{lem:uniform-two-point-estimate} and
		\ref{lem:metric-differential-general-1} hold.
		Let \(\eta\in(0,1)\) be arbitrary.
		By Lemma~\ref{lem:uniform-two-point-estimate}
		with \(R=2L\), for all sufficiently small \(r>0\),
		\begin{equation}
			\label{eq:local-two-point-estimate}
			|d_A(a,b)-N_{A,x}(a-b)|
			\le\frac{\eta}{\sqrt L}r
			\qquad(a,b\in B(x,2Lr)).
		\end{equation}
		
		We first consider \textup{(i)}.
		Since \(c_{x,x+rw}\) is a geodesic midpoint,
		Lemma~\ref{lem:distance-comparison} gives
		\[
		|c_{x,x+rw}-x|
		\le\sqrt L\,d_A(x,c_{x,x+rw})
		=\frac{\sqrt L}{2}d_A(x,x+rw)
		\le\frac L2r.
		\]
		In particular, \(c_{x,x+rw}\in B(x,2Lr)\).
		Moreover,
		\[
		\begin{aligned}
			&B_{d_A}\bigl(c_{x,x+rw},d_A(x,x+rw)\bigr)\\
			&\quad{}\cup
			\bigl(c_{x,x+rw}
			+d_A(x,x+rw)\mathcal B_{N_{A,x}}\bigr)
			\subset B(x,2Lr).
		\end{aligned}
		\]
		Indeed, for
		\(z\in B_{d_A}(c_{x,x+rw},d_A(x,x+rw))\),
		Lemma~\ref{lem:distance-comparison} yields
		\[
		\begin{aligned}
			|z-x|
			&\le\sqrt L\,d_A(z,c_{x,x+rw})+\frac L2r<\sqrt L\,d_A(x,x+rw)+\frac L2r<2Lr.
		\end{aligned}
		\]
		For \(z\in c_{x,x+rw}
		+d_A(x,x+rw)\mathcal B_{N_{A,x}}\),
		Lemmas~\ref{lem:metric-differential-general-1} and
		\ref{lem:distance-comparison} give
		\[
		\begin{aligned}
			|z-x|
			\le\sqrt L\,N_{A,x}(z-c_{x,x+rw})+\frac L2r
			<\sqrt L\,d_A(x,x+rw)+\frac L2r<2Lr.
		\end{aligned}
		\]
		
		By \eqref{eq:local-two-point-estimate} and the inequality
		\(d_A(x,x+rw)\ge r/\sqrt L\), for every
		\[
		z\in
		B_{d_A}\bigl(c_{x,x+rw},d_A(x,x+rw)\bigr)
		\cup
		\bigl(c_{x,x+rw}
		+d_A(x,x+rw)\mathcal B_{N_{A,x}}\bigr),
		\]
		we obtain
		\begin{equation}
			\label{eq:midpoint-distance-error}
			\left|
			d_A(c_{x,x+rw},z)
			-N_{A,x}(z-c_{x,x+rw})
			\right|
			\le\frac{\eta}{\sqrt L}r
			\le\eta\,d_A(x,x+rw).
		\end{equation}
		It follows that
		\[
		\begin{aligned}
			&c_{x,x+rw}
			+(1-\eta)d_A(x,x+rw)\mathcal B_{N_{A,x}}\\
			&\qquad\subset
			B_{d_A}\bigl(c_{x,x+rw},d_A(x,x+rw)\bigr)\\
			&\qquad\subset
			c_{x,x+rw}
			+(1+\eta)d_A(x,x+rw)\mathcal B_{N_{A,x}}.
		\end{aligned}
		\]
		To verify the first inclusion, take
		\[
		z\in c_{x,x+rw}
		+(1-\eta)d_A(x,x+rw)\mathcal B_{N_{A,x}}.
		\]
		Since \(0<\eta<1\), this point belongs to
		\(c_{x,x+rw}+d_A(x,x+rw)\mathcal B_{N_{A,x}}\),
		and \eqref{eq:midpoint-distance-error} gives
		\[
		\begin{aligned}
			d_A(c_{x,x+rw},z)
			&\le N_{A,x}(z-c_{x,x+rw})
			+\eta d_A(x,x+rw)\\
			&<(1-\eta)d_A(x,x+rw)
			+\eta d_A(x,x+rw)\\
			&=d_A(x,x+rw).
		\end{aligned}
		\]
		For the second inclusion, if
		\(z\in B_{d_A}(c_{x,x+rw},d_A(x,x+rw))\),
		then \eqref{eq:midpoint-distance-error} gives
		\[
		\begin{aligned}
			N_{A,x}(z-c_{x,x+rw})
			&\le d_A(c_{x,x+rw},z)
			+\eta d_A(x,x+rw)\\
			&<(1+\eta)d_A(x,x+rw).
		\end{aligned}
		\]
		
		Taking volumes and dividing by \(d_A(x,x+rw)^n\),
		we obtain
		\[
		(1-\eta)^n|\mathcal B_{N_{A,x}}|
		\le
		\frac{
			|B_{d_A}(c_{x,x+rw},d_A(x,x+rw))|
		}{
			d_A(x,x+rw)^n
		}
		\le
		(1+\eta)^n|\mathcal B_{N_{A,x}}|.
		\]
		Since \(\eta>0\) is arbitrary and the bounds are uniform
		in \(w\in S^{n-1}\), we obtain
		\[
		\lim_{r\to0^+}\sup_{w\in S^{n-1}}
		\left|
		\frac{
			|B_{d_A}(c_{x,x+rw},d_A(x,x+rw))|
		}{
			d_A(x,x+rw)^n
		}
		-
		|\mathcal B_{N_{A,x}}|
		\right|=0.
		\]
		Together with \eqref{eq:general-metric-tangent},
		the preceding limit proves \eqref{eq:symmetric-ball-volume}
		for the first choice of \(V_A\).
		
		We next consider \textup{(ii)}.
		We have
		\[
		\begin{aligned}
			&B_{d_A}\bigl(x+rw,d_A(x,x+rw)\bigr)\\
			&\quad{}\cup
			\bigl(x+rw
			+d_A(x,x+rw)\mathcal B_{N_{A,x}}\bigr)
			\subset B(x,2Lr).
		\end{aligned}
		\]
		Indeed, for
		\(z\in B_{d_A}(x+rw,d_A(x,x+rw))\),
		Lemma~\ref{lem:distance-comparison} gives
		\[
		|z-x|
		\le\sqrt L\,d_A(z,x+rw)+r
		<\sqrt L\,d_A(x,x+rw)+r
		\le2Lr.
		\]
		For
		\(z\in x+rw+d_A(x,x+rw)\mathcal B_{N_{A,x}}\),
		Lemmas~\ref{lem:metric-differential-general-1} and
		\ref{lem:distance-comparison} give
		\[
		|z-x|
		\le\sqrt L\,N_{A,x}(z-x-rw)+r
		<\sqrt L\,d_A(x,x+rw)+r
		\le2Lr.
		\]
		Since \(x+rw\in B(x,2Lr)\), applying
		\eqref{eq:local-two-point-estimate} gives
		\[
		\left|
		d_A(x+rw,z)-N_{A,x}(z-x-rw)
		\right|
		\le\frac{\eta}{\sqrt L}r
		\le\eta\,d_A(x,x+rw)
		\]
		for every \(z\) in the above union.
		
		As in \textup{(i)}, we have
		\[
		\begin{aligned}
			&x+rw
			+(1-\eta)d_A(x,x+rw)\mathcal B_{N_{A,x}}\\
			&\qquad\subset
			B_{d_A}\bigl(x+rw,d_A(x,x+rw)\bigr)\\
			&\qquad\subset
			x+rw
			+(1+\eta)d_A(x,x+rw)\mathcal B_{N_{A,x}}.
		\end{aligned}
		\]
		Taking volumes and dividing by \(d_A(x,x+rw)^n\),
		we obtain
		\[
		(1-\eta)^n|\mathcal B_{N_{A,x}}|
		\le
		\frac{
			|B_{d_A}(x+rw,d_A(x,x+rw))|
		}{
			d_A(x,x+rw)^n
		}
		\le
		(1+\eta)^n|\mathcal B_{N_{A,x}}|.
		\]
		Since \(\eta>0\) is arbitrary and the bounds are uniform
		in \(w\in S^{n-1}\), \eqref{eq:general-metric-tangent} yields
		\[
		\lim_{r\to0^+}\sup_{w\in S^{n-1}}
		\left|
		\frac{
			|B_{d_A}(x+rw,d_A(x,x+rw))|
		}{r^n}
		-
		|\mathcal B_{N_{A,x}}|N_{A,x}(w)^n
		\right|=0.
		\]
		On the other hand,
		\eqref{eq:general-ball-volume} and
		\eqref{eq:general-metric-tangent} give
		\[
		\lim_{r\to0^+}\sup_{w\in S^{n-1}}
		\left|
		\frac{
			|B_{d_A}(x,d_A(x,x+rw))|
		}{r^n}
		-
		|\mathcal B_{N_{A,x}}|N_{A,x}(w)^n
		\right|=0.
		\]
		Taking the average of these two volume ratios
		proves \eqref{eq:symmetric-ball-volume}
		for the second choice of \(V_A\).
	\end{proof}
	
	\subsection{Completion of the proof}
	\label{sec:ii-iii}
	
	\begin{proof}[Proof of Lemma~\ref{lem:norm-moment-equivalence}]
		Fix $x$ where the ellipticity bounds hold, $N_{A,x}$ is a norm and \eqref{eq:general-norm-comparison} holds for every $\xi$. These conditions hold almost everywhere.
		\par\emph{Proof of \textup{(i)} $\Rightarrow$\textup{(ii) and (iii)}.}
		Assume that \textup{(i)} holds at this $x$, that is,
		\[
		N_{A,x}(\xi)
		=
		|\sqrt{A(x)^{-1}}\,\xi|
		\qquad \forall \xi\in\mathbb R^n.
		\]
		Thus
		\[
		\mathcal B_{N_{A,x}}
		=
		\sqrt{A(x)}\,B(0,1)
		\qquad\mbox{and}\
		|\mathcal B_{N_{A,x}}|
		=
		\frac{\omega_{n-1}}{n}\sqrt {\det A(x)}.
		\]
		
		For   each \(\xi\in\mathbb R^n\),
		changing variables by \(z=\sqrt{A(x)}\,t\)
		and using polar coordinates gives
		\[
		\begin{aligned}
			\mint-_{\mathcal B_{N_{A,x}}}|\xi\cdot z|^p\,dz
			&=
			\frac{n}{\omega_{n-1}}
			\int_{B(0,1)}
			|\sqrt{A(x)}\,\xi\cdot t|^p\,dt\\
			&=
			\frac{n}{(n+p)\omega_{n-1}}
			\int_{S^{n-1}}
			|\sqrt{A(x)}\,\xi\cdot w|^p\,d\sigma(w)\\
			&=
			\frac{npK_{n,p}}{(n+p)\omega_{n-1}}
			|\sqrt{A(x)}\,\xi|^p.
		\end{aligned}
		\]
		
		On the other hand, for every \(\xi\in\mathbb R^n\), one has
		\[
		\int_{S^{n-1}}
		\frac{|\xi\cdot w|^p}
		{N_{A,x}(w)^{n+p}}\,d\sigma(w)
		=
		\int_{S^{n-1}}
		\frac{|\xi\cdot w|^p}
		{|\sqrt{A(x)^{-1}}\,w|^{n+p}}\,d\sigma(w).
		\]
		To get (iii), it then suffices to prove
		\begin{equation}
			\label{eq:weighted-ellipsoid-moments}
			\begin{aligned}
				pK_{n,p}\sqrt{\det A(x)}
				|\sqrt{A(x)}\,\xi|^p
				&= \int_{S^{n-1}}
				\frac{|\xi\cdot w|^p}
				{|\sqrt{A(x)^{-1}}\,w|^{n+p}}\,d\sigma(w)
			\end{aligned}
		\end{equation}
		
		To see this, the case \(\xi=0\) is immediate.
		Assume \(\xi\ne0\).
		By rotational invariance,
		$$K_{n,p}=\frac1p\int_{S^{n-1}}|\frac{\xi}{|\xi|}\cdot w|^p\,d\sigma(w).$$
		We have
		$$ pK_{n,p}
		|\sqrt{A(x)}\,\xi|^p=
		\int_{S^{n-1}}
		|\sqrt{A(x)}\,\xi\cdot w|^p\,d\sigma(w).
		$$
		Since
		\[
		\begin{aligned}
			\int_{B(0,1)}
			|\sqrt{A(x)}\,\xi\cdot z|^p\,dz
			&=
			\int_0^1 r^{n+p-1}
			\int_{S^{n-1}}
			|\sqrt{A(x)}\,\xi\cdot w|^p
			\,d\sigma(w)\,dr\\
			&=
			\frac1{n+p}
			\int_{S^{n-1}}
			|\sqrt{A(x)}\,\xi\cdot w|^p
			\,d\sigma(w).
		\end{aligned}
		\]
		we know that
		$$ pK_{n,p}
		|\sqrt{A(x)}\,\xi|^p =  (n+p)\int_{B(0,1)}
		|\sqrt{A(x)}\,\xi\cdot z|^p\,dz=
		\frac{(n+p) }{\sqrt{\det A (x)}}\int_{\sqrt{A (x)}B(0,1)}
		|\,\xi\cdot z|^p\,dz
		$$
		This gives
		\begin{align*}
			pK_{n,p}\sqrt{\det A(x)}
			|\sqrt{A(x)}\,\xi|^p
			&=(n+p)\int_{\sqrt{A(x)}B(0,1)}
			|\xi\cdot z|^p\,dz\\
			&=(n+p)\int_{0}^\infty \int_{S^{n-1}} \chi _{\sqrt{A(x)}B(0,1)}(rw)
			|\xi\cdot w|^p r^{n+p-1}\,d\sigma(w)\,dr
		\end{align*}
		Observe that
		$rw\in \sqrt{A(x)}B(0,1)$ if and only if
		$|r\sqrt{A^{-1}(x)}w|<1$ and hence, if and only if,
		$r<1/|\sqrt{A^{-1}(x)}w|$. Therefore,
		\begin{align*}
			pK_{n,p}\sqrt{\det A(x)}
			|\sqrt{A(x)}\,\xi|^p
			&=(n+p)\int_{ S^{n-1}} |\xi\cdot w|^p \int_0^{1/|\sqrt { A^{-1}(x)}w|}
			r^{n-1+p} dr d\sigma(w)\\
			&= \int_{S^{n-1}}
			\frac{|\xi\cdot w|^p}
			{|\sqrt{A(x)^{-1}}\,w|^{n+p}}\,d\sigma(w)
		\end{align*}
		We obtain the above  \eqref{eq:weighted-ellipsoid-moments}.
		
		{\it Proof of (ii)$\Rightarrow$(i)}
		To get (i), it suffices to prove
		\begin{equation}\label{zz-6}
			N_{A,x}(\sqrt{A(x)}\,w)=1
			\qquad(w\in S^{n-1}).
		\end{equation}
		Indeed, for any \(\xi\in\mathbb R^n\setminus\{0\}\),
		applying \eqref{zz-6} to
		\[
		w=\frac{\sqrt{A(x)^{-1}}\,\xi}
		{|\sqrt{A(x)^{-1}}\,\xi|}
		\]
		and using homogeneity, we obtain
		\[
		N_{A,x}(\xi)=|\sqrt{A(x)^{-1}}\,\xi|.
		\]
		The same equality is immediate for \(\xi=0\).
		
		To get \eqref{zz-6}, we only need to prove
		\begin{equation}\label{zz-5}\sqrt{A^{-1}(x)} \mathcal B_{N_{A,x}} =  B(0,1) .
		\end{equation}
		Indeed, assume that \eqref{zz-5} holds for the moment.
		Fix any \(w\in S^{n-1}\). Then \(w\notin  B(0,1)\). By  \eqref{zz-5},
		we have $w\notin \sqrt{A^{-1}(x)} \mathcal B_{N_{A,x}}$, that is, $\sqrt{A(x)}\,w\notin \mathcal B_{N_{A,x}}$. Thus     \(N_{A,x}(\sqrt{A(x)}\,w)\ge1\).
		On the other hand,  for every \(0<r<1\), we have
		\(r w\in  B(0,1)\). By \eqref{zz-5}, we have $rw\in \sqrt{A^{-1}(x)} \mathcal B_{N_{A,x}}$,
		that is, $r\sqrt{A(x)}\,w\in \mathcal B_{N_{A,x}}$.
		By homogeneity, one gets
		\[
		rN_{A,x}(\sqrt{A(x)}\,w)
		=
		N_{A,x}(\sqrt{A(x)}\,rw)<1.
		\]
		Letting \(r\to1^-\) gives
		\(N_{A,x}(\sqrt{A(x)}\,w)\le1\).
		Hence \eqref{zz-6} holds.
		
		Below we prove \eqref{zz-5}.
		Given any $v\in\R^n$, changing	variables by \(z=\sqrt{A(x)}\,t\)
		and then applying \eqref{eq:volume-pointwise-moments}
		with $\xi=\sqrt {A(x)^{-1}}v$,
		we obtain
		$$
		\mint-_{\sqrt{A^{-1}(x)} \mathcal B_{N_{A,x}}}|v\cdot z|^p\,dz
		=\mint-_{\mathcal B_{N_{A,x}}}|\sqrt {A(x)^{-1}}v\cdot z|^p\,dz  =
		\frac{npK_{n,p}}{(n+p)\omega_{n-1}}|v|^p.
		$$
		Using this and recalling
		\[
		\int_{S^{n-1}}|v\cdot z|^p\,d\sigma(v)
		=pK_{n,p}|z|^p,
		\]
		we obtain
		\[
		\mint-_{\sqrt{A^{-1}(x)} \mathcal B_{N_{A,x}}}|z|^p\,dz
		=\frac1{pK_{n,p}}\mint-_{\sqrt{A^{-1}(x)} \mathcal B_{N_{A,x}}}
		\int_{S^{n-1}}|v\cdot z|^p \,d\sigma(v)\,dz
		=\frac{n}{n+p}
		\]
		which implies that
		$$\int_{\sqrt{A^{-1}(x)} \mathcal B_{N_{A,x}}}[|z|^p-\frac{n}{n+p}]\,dz=0$$
		
		On the other hand,
		observe that
		\[
		\begin{aligned}
			\mint-_{B(0,1)}
			|z|^p  dz=  n\int_0^1
			r^p r^{n-1}\,dr=\frac{n}{n+p},
		\end{aligned}
		\]
		and hence
		$$\int_{B(0,1)}
		[|z|^p-\frac{n}{n+p}]  dz=  0.$$
		
		Since \eqref{eq:general-norm-comparison} gives
		\(
		N_{A,x}(\sqrt{A(x)}\,z)\le|z|,
		\)
		we know that
		\[
		\sqrt{A(x)}\,B(0,1)\subset \mathcal B_{N_{A,x}},
		\qquad\text{and hence}\qquad
		B(0,1)\subset
		\sqrt{A(x)^{-1}}\,\mathcal B_{N_{A,x}}.
		\]
		Thus
		\[
		\int_{(\sqrt{A^{-1}(x)} \mathcal B_{N_{A,x}})\setminus \overline{B(0,1)}}
		\left(|z|^p-\frac{n}{n+p}\right)dz=0,
		\]
		Since
		\[
		\begin{aligned}
			\int_{(\sqrt{A^{-1}(x)} \mathcal B_{N_{A,x}})\setminus\overline{B(0,1)}}
			\left(|z|^p-\frac{n}{n+p}\right)dz
			\ge
			\frac{p}{n+p}
			|(\sqrt{A^{-1}(x)} \mathcal B_{N_{A,x}})
			\setminus \overline{B(0,1)}|
		\end{aligned}
		\]
		we know that
		$|(\sqrt{A^{-1}(x)} \mathcal B_{N_{A,x}})
		\setminus \overline{B(0,1)}|=0$.
		The open set  $  (\sqrt{A^{-1}(x)} \mathcal B_{N_{A,x}})\setminus \overline{B(0,1)} $ is
		empty.
		This implies that
		$\sqrt{A^{-1}(x)} \mathcal B_{N_{A,x}} \subset \overline{B(0,1)}$.
		Since  $\mathcal B_{N_{A,x}}$ is open and $B(0,1)\subset \sqrt{A^{-1}(x)} \mathcal B_{N_{A,x}}$, we obtain
		$$\sqrt{A^{-1}(x)} \mathcal B_{N_{A,x}} =  B(0,1) .$$
		
		{\it Proof of (iii)$\Rightarrow$(i)} By \textup{(iii)} and \eqref{eq:weighted-ellipsoid-moments},
		we have, for every \(\xi\in\mathbb R^n\),
		\[
		\int_{S^{n-1}}
		\frac{|\xi\cdot w|^p}
		{N_{A,x}(w)^{n+p}}\,d\sigma(w)
		=
		\int_{S^{n-1}}
		\frac{|\xi\cdot w|^p}
		{|\sqrt{A(x)^{-1}}\,w|^{n+p}}\,d\sigma(w).
		\]
		Since \(N_{A,x}(w)\le|\sqrt{A(x)^{-1}}\,w|\)
		for all \(w\in S^{n-1}\), taking \(\xi=e_1\)
		and noting that \(w_1\ne0\) for \(\sigma\)-almost all
		\(w\in S^{n-1}\), we know that
		\(N_{A,x}(w)=|\sqrt{A(x)^{-1}}\,w|\)
		for \(\sigma\)-almost all \(w\in S^{n-1}\),
		and hence, by continuity and homogeneity,
		the equality holds for all \(w\in\mathbb R^n\).
	\end{proof}
	
	\begin{proof}[Proof of Theorem~\ref{thm:1.1}]
		\emph{Proof of \textup{(i)} $\Rightarrow$\textup{(ii) and (iii)}.}
		Assume that (i) holds. Then \eqref{NA-1} holds.
		For any $u\in W^{1,p}(\R^n)$, by
		Lemma~\ref{lem:norm-moment-equivalence}\textup{(ii)}, one has
		\[
		\begin{aligned}
			\mint-_{\mathcal B_{N_{A,x}}}|Du(x)\cdot z|^p\,dz
			&=
			\frac{npK_{n,p}}{(n+p)\omega_{n-1}}
			|\sqrt{A(x)}\,Du(x)|^p.
		\end{aligned}
		\]
		Applying this and \eqref{eq:general-volume-limit},
		we deduce \eqref{eq:bbm-volume} as desired.
		Thus (ii) holds.
		
		By Lemma~\ref{lem:norm-moment-equivalence}\textup{(iii)},
		\begin{equation*}
			\begin{aligned}
				\int_{S^{n-1}}
				\frac{|Du(x)\cdot w|^p}
				{N_{A,x}(w)^{n+p}}\,d\sigma(w)
				&\quad=
				pK_{n,p}\sqrt{\det A(x)}
				|\sqrt{A(x)}\,Du(x)|^p.
			\end{aligned}
		\end{equation*}
		Applying this and \eqref{eq:general-weighted-limit},
		we deduce \eqref{eq:bbm-weighted} as desired.
		Thus (iii) holds.
		
		\medskip
		\noindent
		\emph{Proof of\textup{ (ii)}$\Rightarrow$  \textup{(i)}.}
		Fix $p$ as in \textup{(ii)}. At each $x$ where the ellipticity bounds and the conclusions of Lemmas~\ref{lem:metric-differential-general-1} and~\ref{lem:metric-differential-general} hold, write
		$$F (x,\xi):= \mint-_{\mathcal B_{N_{A,x}}}|\xi\cdot z|^p\,dz
		-
		\frac{npK_{n,p}}{(n+p)\omega_{n-1}}
		|\sqrt{A(x)}\,\xi|^p\quad\forall \xi\in\R^n.
		$$
		Set $F(x,\xi)=0$ elsewhere. For fixed $\xi$, $F(\cdot,\xi)$ is measurable and bounded. Let $G$ consist of those $x$ for which the preceding bounds and conclusions hold
		and $x$ is a Lebesgue point of  $F(\cdot,\xi)$ for all $\xi\in\mathbb Q^n$.
		Then  $|\R^n\setminus G|=0$.
		We claim that
		\begin{align}\label{F=0}
			\mbox{$F(x,\xi)=0$ for   all $(x,\xi)\in G\times \mathbb Q^n$.}
		\end{align}
		Assume this holds for the moment.  By the continuity of $F$ in $\xi$, we know that
		$F(x,\xi)=0$ for  all $(x,\xi)\in G\times \mathbb R^n$.
		Thus, by Lemma~\ref{lem:norm-moment-equivalence},
		$N_{A,x}(\xi)=|\sqrt{A(x)^{-1} }\xi| $ in $ G\times  \mathbb R^n$.
		By Theorem~\ref{thm:rademacher-equivalence}, \textup{(i)} holds.
		
		To see the claim \eqref{F=0}, first note that \eqref{eq:general-volume-limit} and the assumption
		\eqref{eq:bbm-volume}  yield
		\begin{equation}
			\label{eq:volume-energy-identity}
			\begin{aligned}
				\int_{\mathbb R^n} F (x,Du(x) )\,dx=0
				\quad\mbox{for all \(u\in C_c^\infty(\mathbb R^n)\).}
			\end{aligned}
		\end{equation}
		
		Next, given any \(0\ne \xi\in \mathbb Q^n\),  we use \eqref {eq:volume-energy-identity} to
		prove
		\begin{align}\label{F=Oeps}
			\lim_{k\to\infty}\int_{\mathbb R^n}
			|\varphi(x)\cos(k\xi\cdot x)|^p F (x,\xi)\,dx=0
		\end{align}
		for any \(\varphi\in C_c^\infty(\mathbb R^n)\).
		Indeed, assume that $\varphi$ is supported in the compact subset $K$,  and
		set
		\[
		u_k(x)=\frac1k\varphi(x)\sin(k\xi\cdot x).
		\]
		Obviously,
		\[
		Du_k(x)
		=
		\varphi(x)\xi\cos(k\xi\cdot x)
		+
		\frac1kD\varphi(x)\sin(k\xi\cdot x).
		\]
		and hence
		$$  0\le | Du_k(x)|\le [|\xi|\|\varphi\|_{L^\infty(\R^n)}+ \frac1k \|D\varphi\|_{L^\infty(\R^n)}]\chi_K(x) \quad\forall x\in \R^n.$$
		Since
		\[
		\bigl||a|^p-|b|^p\bigr|
		\le p(|a|+|b|)^{p-1}|a-b|,
		\]
		we obtain
		\begin{align*}
			&\left|
			|Du_k(x)\cdot z|^p
			-|\varphi(x)\cos(k\xi\cdot x)\xi\cdot z|^p
			\right|\\
			&\le \frac pk
			\left[
			|Du_k(x)\cdot z|
			+|\varphi(x)\cos(k\xi\cdot x)\xi\cdot z|
			\right]^{p-1}
			|\sin(k\xi\cdot x)|\,|D\varphi(x)\cdot z|\\
			&\le \frac pk |z|^p
			\left[
			2|\xi|\|\varphi\|_{L^\infty(\R^n)}
			+\frac1k\|D\varphi\|_{L^\infty(\R^n)}
			\right]^{p-1}
			\|D\varphi\|_{L^\infty(\R^n)}\chi_K(x)\\
			&\le \frac{p2^{p-1}}k L^{p/2}
			\left[
			|\xi|\|\varphi\|_{L^\infty(\R^n)}
			+\|D\varphi\|_{L^\infty(\R^n)}
			\right]^{p-1}
			\|D\varphi\|_{L^\infty(\R^n)}\chi_K(x).
		\end{align*}
		where $ |z|<\sqrt L$ for all $z\in\mathcal B_{N_{A,x}}$.
		Similarly,
		\begin{align*}
			&\left|
			|\sqrt{A(x)}\,Du_k(x)|^p
			-|\varphi(x)\cos(k\xi\cdot x)\sqrt{A(x)}\,\xi|^p
			\right|\\
			&\le \frac pk
			\left[
			|\sqrt{A(x)}\,Du_k(x)|
			+|\varphi(x)\cos(k\xi\cdot x)\sqrt{A(x)}\,\xi|
			\right]^{p-1}
			|\sin(k\xi\cdot x)|\,|\sqrt{A(x)}D\varphi(x)|\\
			&\le \frac pk L^{p/2}
			\left[
			2|\xi|\|\varphi\|_{L^\infty(\R^n)}
			+\frac1k\|D\varphi\|_{L^\infty(\R^n)}
			\right]^{p-1}
			\|D\varphi\|_{L^\infty(\R^n)}\chi_K(x)\\
			&\le \frac{p2^{p-1}}k L^{p/2}
			\left[
			|\xi|\|\varphi\|_{L^\infty(\R^n)}
			+\|D\varphi\|_{L^\infty(\R^n)}
			\right]^{p-1}
			\|D\varphi\|_{L^\infty(\R^n)}\chi_K(x).
		\end{align*}
		Thus    by \eqref{eq:volume-energy-identity}  we have
		\begin{align*}
			& 	\int_{\mathbb R^n}
			|\varphi(x)\cos(k\xi\cdot x)|^p F (x,\xi)
			dx  = \int_{\mathbb R^n} F(x,Du_k(x))
			dx +O(\frac1k) =O(\frac1k),
		\end{align*}
		which leads to \eqref{F=Oeps}.
		
		On the other hand, for any \(f\in L^1(\mathbb R^n)\), the
		Riemann--Lebesgue lemma and uniform approximation
		by trigonometric polynomials give
		\[
		\begin{aligned}
			&\lim_{k\to\infty}
			\int_{\mathbb R^n}
			f(x)|\cos(k\xi\cdot x)|^p\,dx =
			\left(
			\frac1{2\pi}\int_0^{2\pi}|\cos t|^p\,dt
			\right)
			\int_{\mathbb R^n}f(x)\,dx.
		\end{aligned}
		\]
		Applying  this to \( |\varphi(x)|^pF(x,\xi)\),
		we have
		$$	 \lim_{k\to\infty } 	\int_{\mathbb R^n}
		|\varphi(x)\cos(k\xi\cdot x)|^p F(x,\xi)\,dx
		=\left(\frac1{2\pi}\int_0^{2\pi}|\cos t|^p\,dt\right)
		\int_{\mathbb R^n}|\varphi|^pF(x,\xi)\,dx.
		$$
		This together with \eqref{F=Oeps} implies
		\begin{equation}
			\label{eq:volume-localized-identity}
			\int_{\mathbb R^n}|\varphi(x)|^pF(x,\xi)\,dx=0.
		\end{equation}
		
		Finally, choose
		\(0\le \psi \in C_c^\infty(B(0,1))\) with $\int_{\R^n} |\psi (z)|^p\,dz=1$
		and write
		\[
		\varphi_\epsilon(x)= \epsilon^{-n}|
		\psi \!\left(\frac{x}{\epsilon}\right)|^p .
		\]
		For any $z\in\R^n$,
		applying \eqref{eq:volume-localized-identity} to $[\varphi_\epsilon(z-\cdot)]^{1/p}$
		we have
		\[
		\begin{aligned}
			0
			&=
			\int_{\mathbb R^n}
			\varphi_\epsilon(z-x)F(x,\xi)\,dx
			=\bigl(\varphi_\epsilon\ast F(\cdot,\xi)\bigr)(z)
		\end{aligned}
		\]
		Sending $\epsilon\to0$ we get $F(z,\xi)=0$ at every Lebesgue point  $z$ of $F(\cdot,\xi)$.
		Since \(\xi\in\mathbb Q^n\setminus\{0\}\) was arbitrary
		and \(F(z,0)=0\), the definition of \(G\) yields
		\eqref{F=0}.
		
		\emph{Proof of \textup{(iii)}$\Rightarrow$\textup{(i)}.}
		Fix $p$ as in \textup{(iii)}. For almost every $x\in\R^n$, write
		$$ H(x,w):=\frac1{N_{A,x}(w)^{n+p}}
		-
		\frac1{|\sqrt{A(x)^{-1}}\,w|^{n+p}} \quad\forall w\in S^{n-1}.$$
		Choose $G$ to consist of the points $x$ where the ellipticity bounds and \eqref{eq:general-norm-comparison} hold,
		$N_{A,x}$ is a norm and $x$ is a Lebesgue point of
		$H(\cdot ,w)$ for all  $ w\in S^{n-1}\cap\mathbb Q^n$.
		Then $|\R^n\setminus G|=0$ and, by \eqref{eq:general-norm-comparison},   $H \ge0$
		in $ G\times  S^{n-1} $.
		To get (i), it then suffices to show that
		$H=0$ on $G\times(S^{n-1}\cap\mathbb Q^n)$.
		Indeed, by the continuity of \(H\) in \(w\),
		\(H=0\) in \(G\times S^{n-1}\).
		Thus \(N_{A,x}(w)=|\sqrt{A^{-1}(x)}\,w|\)
		for all \((x,w)\in G\times S^{n-1}\).
		By homogeneity of both norms,
		\(N_{A,x}(\xi)=|\sqrt{A^{-1}(x)}\,\xi|\)
		for all \((x,\xi)\in G\times\mathbb R^n\).
		By Theorem~\ref{thm:rademacher-equivalence}, \textup{(i)} holds.
		
		To see   $H =0$ in $ G\times  (S^{n-1}\cap\mathbb  Q^n)$, first
		combining \eqref{eq:general-weighted-limit} with the assumption
		\eqref{eq:bbm-weighted}, we obtain
		\begin{equation}
			\label{eq:weighted-energy-identity}
			\frac1p\int_{\mathbb R^n}q(x)^2
			\int_{S^{n-1}}
			\frac{|Du(x)\cdot w|^p}
			{N_{A,x}(w)^{n+p}}
			\,d\sigma(w)\,dx
			=
			K_{n,p}\int_{\mathbb R^n}
			q(x)|\sqrt{A(x)}Du(x)|^p\,dx.
		\end{equation}
		for every \(u\in C_c^\infty(\mathbb R^n)\).
		Since the  identity
		\eqref{eq:weighted-ellipsoid-moments} gives
		\[
		\int_{S^{n-1}}
		\frac{|Du(x)\cdot w|^p}
		{|\sqrt{A(x)^{-1}}\,w|^{n+p}}
		\,d\sigma(w)
		=
		pK_{n,p}\sqrt{\det A(x)}
		|\sqrt{A(x)}Du(x)|^p,
		\]
		using \(q(x)^2\sqrt{\det A(x)}=q(x)\), we may
		rewrite \eqref{eq:weighted-energy-identity} as
		\begin{align}\label{intH=0}
			0={}&
			\int_{\mathbb R^n}q(x)^2
			\int_{S^{n-1}}|Du(x)\cdot w|^p  H(x,w)
			\,d\sigma(w)\,dx
		\end{align}
		for every \(u\in C_c^\infty(\mathbb R^n)\).
		
		Next we use \eqref {intH=0} to prove
		\begin{align}\label{intH=0-j}
			\int_{S^{n-1}}|w_j|^p H(x,w)
			\,d\sigma(w)=0
		\end{align}
		for almost all \(x\in \R^n\), and all $j=1,\cdots,n$.
		Indeed, given  an integer $R>1$ and $j$,
		let
		\(\varphi_R\in C_c^\infty(\mathbb R^n)\)   so that
		\(\varphi_R=1\) in \(B(0,R)\) and $\varphi_R\ge 0$ in $\R^n$.
		Applying \eqref{intH=0} to
		\[
		x_j\varphi_R(x)
		\]
		by \(D(x_j\varphi_R)\cdot w=w_j\) on \(B(0,R)\),
		\(q(x)>0\) and $H\ge0$,
		we obtain \eqref{intH=0-j}
		for almost all \(x\in B(0,R)\).
		Taking the union of the exceptional sets over all integers \(R>1\) and all \(j=1,\ldots,n\),
		we see that \eqref{intH=0-j} holds simultaneously for all $j$ at almost every $x\in G$. For each such $x$,
		summing \eqref{intH=0-j} over all $j$ we obtain
		\[
		\begin{aligned}
			\int_{S^{n-1}}
			\left(\sum_{j=1}^n|w_j|^p\right)H(x,w)
			\,d\sigma(w)=0.
		\end{aligned}
		\]
		Since $H(x,\cdot)\ge0$ and $\sum_{j=1}^n|w_j|^p>0$ on $S^{n-1}$,
		we have $H(x,w)=0$ for $\sigma$-almost every $w$.
		By continuity and the full support of $\sigma$, this holds for every $w\in S^{n-1}$. For each $w\in S^{n-1}\cap\mathbb Q^n$, the function $H(\cdot,w)$ thus vanishes almost everywhere and hence at each of its Lebesgue points in $G$.
		
	\end{proof}
	
	\section{Proof of Theorem~\ref{thm:manifold-bbm}}
	\label{subsec:proof-manifold-bbm}
	
	Let $(M,g)$ be as in Theorem~\ref{thm:manifold-bbm}.
	Let $A$ be a diffusion on $\mathbb R^n$ and $1\le r<\infty$.
	As in the proof of Theorem~\ref{thm:1.1}, we set
	\[
	H_{A,r}(x,w):=
	\frac{1}{N_{A,x}(w)^{n+r}}
	-\frac{1}{|\sqrt{A(x)^{-1}}w|^{n+r}}
	\]
	for almost every $x\in\mathbb R^n$ and every $w\in S^{n-1}$.
	By \eqref{eq:general-norm-comparison},
	\begin{equation}\label{eq:manifold-bbm-H-nonnegative}
		H_{A,r}(x,w)\ge0
		\qquad\text{for almost every }x\in\mathbb R^n
		\text{ and every }w\in S^{n-1}.
	\end{equation}
	
	We first estimate the contribution to the BBM integral
	from pairs of points separated by a positive distance.
	
	\begin{lem}\label{lem:bbm-tail-estimate}
		Let $(X,d,\nu)$ be a metric measure space such that, for some
		$o\in X$ and $C>0$,
		\begin{equation}\label{eq:volume-growth}
			\nu(B_d(o,R))\le CR^n
			\qquad\text{for every }R\ge1.
		\end{equation}
		Let $1\le r<\infty$ and $f\in L^r(X,\nu)$.
		Then the following statements hold.
		\begin{enumerate}
			\item[\textup{(i)}]
			For every open set $G\subseteq X$ and every Borel set
			$F\Subset G$,
			\begin{equation}\label{eq:manifold-bbm-tail-estimate}
				\lim_{\alpha\to1^-}(1-\alpha)
				\int_F\int_{X\setminus G}
				\frac{|f(y)-f(x)|^r}{d(x,y)^{n+\alpha r}}
				\,d\nu(y)\,d\nu(x)=0.
			\end{equation}
			
			\item[\textup{(ii)}]
			If $f=0$ $\nu$-almost everywhere outside a compact set
			$K\subseteq X$, then, for every open set $G$ containing $K$,
			\begin{equation}\label{eq:manifold-bbm-support-tail}
				\lim_{\alpha\to1^-}(1-\alpha)
				\int_{X\setminus G}\int_X
				\frac{|f(y)-f(x)|^r}{d(x,y)^{n+\alpha r}}
				\,d\nu(y)\,d\nu(x)=0.
			\end{equation}
		\end{enumerate}
	\end{lem}
	
	\begin{proof}
		We first prove \textup{(i)}. We may assume that $F$ is nonempty.
		Since $F\Subset G$, there exists $\delta\in(0,1)$ such that
		$d(x,y)\ge\delta$ for all $x\in F$ and $y\in X\setminus G$.
		To prove \eqref{eq:manifold-bbm-tail-estimate}, it suffices
		to show that
		\begin{equation}\label{eq:bbm-tail-uniform-bound}
			C_0:=\sup_{1/2<\alpha<1}\sup_{x\in F}
			\int_{X\setminus G}
			\frac{d\nu(y)}{d(x,y)^{n+\alpha r}}<\infty.
		\end{equation}
		Indeed, assuming \eqref{eq:bbm-tail-uniform-bound} and using
		$|f(y)-f(x)|^r\le 2^{r-1}(|f(x)|^r+|f(y)|^r)$, we obtain,
		for every $1/2<\alpha<1$,
		\[
		\begin{aligned}
			&\int_F\int_{X\setminus G}
			\frac{|f(y)-f(x)|^r}{d(x,y)^{n+\alpha r}}
			\,d\nu(y)\,d\nu(x)\\
			&\quad\le 2^{r-1}C_0\int_F |f(x)|^r\,d\nu(x)
			+2^{r-1}\delta^{-n-r}\nu(F)
			\int_{X\setminus G}|f(y)|^r\,d\nu(y).
		\end{aligned}
		\]
		Since $\nu(F)<\infty$ by the volume growth assumption
		\eqref{eq:volume-growth}, multiplying both sides by $1-\alpha$
		and letting $\alpha\to1^-$ gives
		\eqref{eq:manifold-bbm-tail-estimate}.
		
		It remains to prove \eqref{eq:bbm-tail-uniform-bound}.
		Set $R_F:=1+\sup_{z\in F}d(o,z)<\infty$.
		For $x\in F$ and $t\ge\delta$, the inclusion
		$B_d(x,t)\subseteq B_d(o,R_F+t)$ gives
		\[
		\nu(B_d(x,t))\le C(R_F+t)^n
		\le C_{F,\delta}t^n.
		\]
		For every $x\in F$, we have
		$X\setminus G\subseteq X\setminus B_d(x,\delta)$.
		Decomposing the latter set into dyadic annuli and using
		the preceding volume estimate, we obtain, for every
		$1/2<\alpha<1$,
		\[
		\begin{aligned}
			\int_{X\setminus G}
			\frac{d\nu(y)}{d(x,y)^{n+\alpha r}}
			&\le\sum_{j=0}^\infty
			\int_{B_d(x,2^{j+1}\delta)\setminus B_d(x,2^j\delta)}
			\frac{d\nu(y)}{d(x,y)^{n+\alpha r}}\\
			&\le\sum_{j=0}^\infty
			\frac{\nu(B_d(x,2^{j+1}\delta))}
			{(2^j\delta)^{n+\alpha r}}\\
			&\le 2^n C_{F,\delta}\delta^{-\alpha r}
			\sum_{j=0}^\infty 2^{-j\alpha r}\\
			&\le 2^n C_{F,\delta}\delta^{-r}
			\sum_{j=0}^\infty 2^{-jr/2}<\infty.
		\end{aligned}
		\]
		This proves \eqref{eq:bbm-tail-uniform-bound} and hence
		\textup{(i)}.
		
		To prove \textup{(ii)}, observe that
		$X\setminus G\subseteq X\setminus K$ and that $f$ vanishes
		$\nu$-almost everywhere on $X\setminus K$. Thus,
		\[
		\begin{aligned}
			&\int_{X\setminus G}\int_X
			\frac{|f(y)-f(x)|^r}{d(x,y)^{n+\alpha r}}
			\,d\nu(y)\,d\nu(x)\\
			&\quad=\int_{X\setminus G}\int_K
			\frac{|f(y)-f(x)|^r}{d(x,y)^{n+\alpha r}}
			\,d\nu(y)\,d\nu(x)\\
			&\quad=\int_K\int_{X\setminus G}
			\frac{|f(y)-f(x)|^r}{d(x,y)^{n+\alpha r}}
			\,d\nu(y)\,d\nu(x),
		\end{aligned}
		\]
		where the second equality follows from Tonelli's theorem
		and the symmetry of the integrand.
		Since $K\Subset G$, \textup{(i)} with $F=K$ gives
		\eqref{eq:manifold-bbm-support-tail}.
	\end{proof}
	
	We next establish the following local BBM formula.
	
	\begin{lem}\label{lem:manifold-bbm-local-identity}
		Fix $1\le r<\infty$ and $\beta\in\Lambda$.
		Let $U\Subset U_\beta$ be open and let $A$ be a diffusion
		on $\mathbb R^n$ such that
		\begin{equation}\label{eq:manifold-bbm-local-coefficients}
			A(x)=g_\beta(x)^{-1}
			\qquad\text{for almost every }x\in\phi_\beta(U)
		\end{equation}
		and
		\begin{equation}\label{eq:manifold-bbm-local-distance}
			d_g(p,q)
			=d_{g_\beta}(\phi_\beta(p),\phi_\beta(q))
			=d_A(\phi_\beta(p),\phi_\beta(q))
			\qquad\text{for all }p,q\in U.
		\end{equation}
		Let $V\Subset U$ be open and set $E=\phi_\beta(V)$.
		Then, for every $u\in W^{1,r}_{\mathrm{co}}(M,g,\mu_g)$,
		\begin{equation}\label{eq:manifold-bbm-local-identity}
			\begin{aligned}
				&\lim_{\alpha\to1^-}(1-\alpha)
				\int_V\int_M
				\frac{|u(q)-u(p)|^r}{d_g(p,q)^{n+\alpha r}}
				\,d\mu_g(q)\,d\mu_g(p)\\
				&\quad=K_{n,r}\int_V|\nabla_g u|_g^r\,d\mu_g\\
				&\qquad+\frac1r\int_E\det(A(x)^{-1})
				\int_{S^{n-1}}|Du_\beta(x)\cdot w|^r H_{A,r}(x,w)
				\,d\sigma(w)\,dx.
			\end{aligned}
		\end{equation}
		Moreover, the last term in
		\eqref{eq:manifold-bbm-local-identity} vanishes if and only if,
		for almost every $x\in E$ with $Du_\beta(x)\ne0$,
		\begin{equation}\label{eq:manifold-bbm-local-tangency}
			N_{A,x}(w)=|\sqrt{A(x)^{-1}}w|
			\qquad\text{for every }w\in S^{n-1}.
		\end{equation}
	\end{lem}
	
	\begin{proof}
		Fix $u\in W^{1,r}_{\mathrm{co}}(M,g,\mu_g)$.
		By \eqref{riem-vol} and
		\eqref{eq:manifold-bbm-local-coefficients}, we have
		\begin{equation}\label{eq:manifold-bbm-local-volume}
			(\phi_\beta)_\#(\mu_g|_U)=\mu_A|_{\phi_\beta(U)}.
		\end{equation}
		Choose an open set $W$ such that
		$E\Subset W\Subset\phi_\beta(U)$ and let
		$\eta\in C_c^\infty(\phi_\beta(U))$ satisfy $\eta=1$ on $W$.
		Since $u_\beta\in W^{1,r}_{\mathrm{loc}}(\mathbb R^n)$,
		we have
		$
		v:=\eta u_\beta\in W^{1,r}(\mathbb R^n).
		$
		
		To prove \eqref{eq:manifold-bbm-local-identity},
		it suffices to show that
		\begin{equation}\label{eq:manifold-bbm-energy-localization}
			\begin{aligned}
				&(1-\alpha)\int_V\int_M
				\frac{|u(q)-u(p)|^r}{d_g(p,q)^{n+\alpha r}}
				\,d\mu_g(q)\,d\mu_g(p)\\
				&\quad=(1-\alpha)\int_E\int_{\mathbb R^n}
				\frac{|v(y)-v(x)|^r}{d_A(x,y)^{n+\alpha r}}
				\,d\mu_A(y)\,d\mu_A(x)+o(1)
			\end{aligned}
		\end{equation}
		as $\alpha\to1^-$.
		
		Assume \eqref{eq:manifold-bbm-energy-localization} for the
		moment. Applying \eqref{eq:localized-weighted-bbm} to $v$
		and using $Dv=Du_\beta$ almost everywhere on $E$, we obtain
		\begin{equation}\label{eq:manifold-bbm-coordinate-limit}
			\begin{aligned}
				&\lim_{\alpha\to1^-}(1-\alpha)
				\int_V\int_M
				\frac{|u(q)-u(p)|^r}{d_g(p,q)^{n+\alpha r}}
				\,d\mu_g(q)\,d\mu_g(p)\\
				&\quad=\frac1r\int_E\det(A(x)^{-1})
				\int_{S^{n-1}}
				\frac{|Du_\beta(x)\cdot w|^r}
				{N_{A,x}(w)^{n+r}}
				\,d\sigma(w)\,dx.
			\end{aligned}
		\end{equation}
		On the other hand, by
		\eqref{eq:weak-differential-coordinate-norm},
		\eqref{eq:manifold-bbm-local-coefficients},
		\eqref{eq:manifold-bbm-local-volume} and
		\eqref{eq:weighted-ellipsoid-moments}, we have
		\[
		\begin{aligned}
			K_{n,r}\int_V|\nabla_g u|_g^r\,d\mu_g
			&=K_{n,r}\int_E
			\bigl|\sqrt{A(x)}Du_\beta(x)\bigr|^r\,d\mu_A(x)\\
			&=\frac1r\int_E\det(A(x)^{-1})
			\int_{S^{n-1}}
			\frac{|Du_\beta(x)\cdot w|^r}
			{|\sqrt{A(x)^{-1}}w|^{n+r}}
			\,d\sigma(w)\,dx.
		\end{aligned}
		\]
		Combining this with \eqref{eq:manifold-bbm-coordinate-limit}
		and the definition of $H_{A,r}$, we obtain
		\eqref{eq:manifold-bbm-local-identity}.
		
		It remains to prove \eqref{eq:manifold-bbm-energy-localization}.
		Set $\widetilde W=\phi_\beta^{-1}(W)$.
		Since $v=u_\beta$ on $W$, by
		\eqref{eq:manifold-bbm-local-distance} and
		\eqref{eq:manifold-bbm-local-volume}, we have
		\begin{equation}\label{eq:manifold-bbm-near-diagonal}
			\begin{aligned}
				&\int_V\int_{\widetilde W}
				\frac{|u(q)-u(p)|^r}{d_g(p,q)^{n+\alpha r}}
				\,d\mu_g(q)\,d\mu_g(p)\\
				&\quad=\int_E\int_W
				\frac{|v(y)-v(x)|^r}{d_A(x,y)^{n+\alpha r}}
				\,d\mu_A(y)\,d\mu_A(x).
			\end{aligned}
		\end{equation}
		To obtain \eqref{eq:manifold-bbm-energy-localization},
		it remains to estimate the contributions from
		$V\times(M\setminus\widetilde W)$ and
		$E\times(\mathbb R^n\setminus W)$.
		By \eqref{eq:manifold-volume-growth} and
		Lemma~\ref{lem:distance-comparison}, respectively,
		$(M,d_g,\mu_g)$ and $(\mathbb R^n,d_A,\mu_A)$ satisfy the
		volume growth assumption \eqref{eq:volume-growth}
		of Lemma~\ref{lem:bbm-tail-estimate}.
		Moreover, $v\in L^r(\mathbb R^n,\mu_A)$ by the uniform
		ellipticity of $A$.
		Since $V\Subset\widetilde W$ and $E\Subset W$, applying
		Lemma~\ref{lem:bbm-tail-estimate}\textup{(i)} with
		$(F,G,f)=(V,\widetilde W,u)$ and $(E,W,v)$, respectively,
		and using \eqref{eq:manifold-bbm-near-diagonal}, we obtain
		\eqref{eq:manifold-bbm-energy-localization}.
		
		Finally, we prove the last assertion.
		Suppose that the last term in
		\eqref{eq:manifold-bbm-local-identity} vanishes.
		By \eqref{eq:manifold-bbm-H-nonnegative} and the positivity
		of $\det(A(x)^{-1})$, we have
		\[
		\int_{S^{n-1}}|Du_\beta(x)\cdot w|^r H_{A,r}(x,w)
		\,d\sigma(w)=0
		\qquad\text{for almost every }x\in E.
		\]
		Fix such an $x$ with $Du_\beta(x)\ne0$ and with
		$H_{A,r}(x,\cdot)$ nonnegative and continuous on $S^{n-1}$.
		Since
		\[
		\sigma\bigl(\{w\in S^{n-1}:Du_\beta(x)\cdot w=0\}\bigr)=0,
		\]
		we obtain $H_{A,r}(x,w)=0$ for $\sigma$-almost every
		$w\in S^{n-1}$ and hence, by continuity, for every
		$w\in S^{n-1}$. This proves
		\eqref{eq:manifold-bbm-local-tangency}.
		
		Conversely, assume that
		\eqref{eq:manifold-bbm-local-tangency} holds for almost
		every $x\in E$ with $Du_\beta(x)\ne0$.
		By the definition of $H_{A,r}$, we have
		\[
		|Du_\beta(x)\cdot w|^r H_{A,r}(x,w)=0
		\qquad\text{for almost every }x\in E
		\text{ and every }w\in S^{n-1}.
		\]
		Thus the last term in
		\eqref{eq:manifold-bbm-local-identity} vanishes.
	\end{proof}
	
	We now construct diffusions satisfying the hypotheses of
	Lemma~\ref{lem:manifold-bbm-local-identity}.
	For each $\beta\in\Lambda$ and $m\in\mathbb N$, define
	\begin{equation}\label{eq:manifold-bbm-truncated-diffusion}
		A_{\beta,m}(x):=
		\begin{cases}
			g_\beta(x)^{-1}, & x\in B(0,m),\\
			I_n, & x\notin B(0,m).
		\end{cases}
	\end{equation}
	By \eqref{ellip}, $A_{\beta,m}$ is a diffusion on $\mathbb R^n$.
	By \cite[Lemmas~6.4 and~4.10]{Radmacher}, every
	$p_0\in\phi_\beta^{-1}(B(0,m))$ has an open neighbourhood
	$U\Subset U_\beta$ such that $\phi_\beta(U)\subset B(0,m)$
	and \eqref{eq:manifold-bbm-local-distance} holds with
	$A=A_{\beta,m}$. On $\phi_\beta(U)$, the identity
	\eqref{eq:manifold-bbm-local-coefficients} follows directly
	from \eqref{eq:manifold-bbm-truncated-diffusion}.
	
	\begin{proof}[Proof of \textup{(i)}$\Rightarrow$\textup{(ii)}
		in Theorem~\ref{thm:manifold-bbm}]
		Assume \textup{(i)}. Fix $1\le r<\infty$ and let
		$u\in W^{1,r}_{\mathrm{co}}(M,g,\mu_g)$ have compact support
		$K:=\operatorname{supp}u$.
		We claim that, for every $\beta\in\Lambda$ and every
		$p_0\in U_\beta$, there exists an open neighbourhood
		$U\Subset U_\beta$ of $p_0$ such that, for every open
		set $V\Subset U$,
		\begin{equation}\label{eq:manifold-bbm-on-open-set}
			\lim_{\alpha\to1^-}(1-\alpha)
			\int_V\int_M
			\frac{|u(q)-u(p)|^r}{d_g(p,q)^{n+\alpha r}}
			\,d\mu_g(q)\,d\mu_g(p)
			=K_{n,r}\int_V|\nabla_g u|_g^r\,d\mu_g.
		\end{equation}
		
		Assume the claim. For each $p_0\in K$, choose a neighbourhood
		$U$ as in the claim and an open set $V$ with $p_0\in V\Subset U$.
		By compactness of $K$, we may choose finitely many such pairs
		$(V_j,U_j)$, $j=1,\ldots,N$, with
		\[
		K\subseteq D:=\bigcup_{j=1}^N V_j.
		\]
		Set
		\[
		\mathcal I:=\{I\subseteq\{1,\ldots,N\}:I\ne\varnothing\},
		\qquad
		V_I:=\bigcap_{j\in I}V_j,\quad I\in\mathcal I.
		\]
		Since $V_I\Subset U_j$ for every $j\in I$,
		\eqref{eq:manifold-bbm-on-open-set} holds with $V=V_I$.
		By the inclusion-exclusion formula,
		\[
		\mathbf{1}_D
		=\sum_{I\in\mathcal I}(-1)^{|I|+1}\mathbf{1}_{V_I}.
		\]
		Thus, applying \eqref{eq:manifold-bbm-on-open-set}, we obtain
		\[
		\begin{aligned}
			&\lim_{\alpha\to1^-}(1-\alpha)
			\int_D\int_M
			\frac{|u(q)-u(p)|^r}{d_g(p,q)^{n+\alpha r}}
			\,d\mu_g(q)\,d\mu_g(p)\\
			&\quad=
			\sum_{I\in\mathcal I}(-1)^{|I|+1}
			\lim_{\alpha\to1^-}(1-\alpha)
			\int_{V_I}\int_M
			\frac{|u(q)-u(p)|^r}{d_g(p,q)^{n+\alpha r}}
			\,d\mu_g(q)\,d\mu_g(p)\\
			&\quad=K_{n,r}
			\sum_{I\in\mathcal I}(-1)^{|I|+1}
			\int_{V_I}|\nabla_g u|_g^r\,d\mu_g\\
			&\quad=K_{n,r}\int_D|\nabla_g u|_g^r\,d\mu_g.
		\end{aligned}
		\]
		Since $|\nabla_g u|_g=0$ $\mu_g$-almost everywhere on
		$M\setminus D$, Lemma~\ref{lem:bbm-tail-estimate}\textup{(ii)}
		with $G=D$ now gives \eqref{eq:bbm-manifold}.
		
		It remains to prove the claim. Fix $\beta\in\Lambda$ and
		$p_0\in U_\beta$. Choose $m\in\mathbb N$ with
		$\phi_\beta(p_0)\in B(0,m)$ and an open neighbourhood
		$U\Subset U_\beta$ of $p_0$ such that
		$\phi_\beta(U)\subset B(0,m)$ and
		\eqref{eq:manifold-bbm-local-distance} holds with
		$A=A_{\beta,m}$.
		
		By \textup{(i)} and \cite[Lemma~6.6 and
		Remark~4.11\textup{(i)}]{Radmacher}, $A_{\beta,m}$
		satisfies the Rademacher property.
		Hence, by \cite[Theorem~1.3]{Radmacher} and
		Lemma~\ref{lem:metric-differential-general-1}, we have
		\[
		N_{A_{\beta,m},x}(w)=|\sqrt{A_{\beta,m}(x)^{-1}}w|
		\qquad\text{for almost every }x\in\mathbb R^n
		\text{ and every }w\in S^{n-1}.
		\]
		Applying Lemma~\ref{lem:manifold-bbm-local-identity}
		with $A=A_{\beta,m}$ to any open set $V\Subset U$,
		we obtain \eqref{eq:manifold-bbm-on-open-set}, as desired.
	\end{proof}
	
	\begin{proof}[Proof of \textup{(ii)}$\Rightarrow$\textup{(i)}
		in Theorem~\ref{thm:manifold-bbm}]
		Assume that \eqref{eq:bbm-manifold} holds for some
		$1\le r<\infty$ and every compactly supported
		$u\in W^{1,r}_{\mathrm{co}}(M,g,\mu_g)$.
		Fix $\beta\in\Lambda$ and $p_0\in U_\beta$.
		Choose $m\in\mathbb N$ with $\phi_\beta(p_0)\in B(0,m)$
		and an open neighbourhood $U\Subset U_\beta$ of $p_0$
		such that $\phi_\beta(U)\subset B(0,m)$ and
		\eqref{eq:manifold-bbm-local-distance} holds with
		$A=A_{\beta,m}$.
		
		Let $V$ be an open set with $p_0\in V\Subset U$ and set
		$E=\phi_\beta(V)$. Choose a ball $B$ with
		$\phi_\beta(p_0)\in B\Subset E$.
		We claim that, for almost every $x\in B$,
		\begin{equation}\label{eq:manifold-bbm-tangent-identity}
			N_{A_{\beta,m},x}(w)=|\sqrt{A_{\beta,m}(x)^{-1}}w|
			=|g_\beta(x)^{1/2}w|
			\qquad\text{for every }w\in S^{n-1}.
		\end{equation}
		
		Assume the claim. Since $B\Subset E$, we obtain from
		\eqref{eq:manifold-bbm-local-distance} that
		\[
		d_{g_\beta}(x,x+\rho w)=d_{A_{\beta,m}}(x,x+\rho w)
		\qquad\text{for every }x\in B,\quad w\in S^{n-1},
		\]
		for all sufficiently small $\rho>0$.
		Thus, by Lemma~\ref{lem:metric-differential-general-1}
		and \eqref{eq:manifold-bbm-tangent-identity}, we obtain
		\[
		\lim_{\rho\downarrow0}
		\sup_{w\in S^{n-1}}
		\left|
		\frac{d_{g_\beta}(x,x+\rho w)}{\rho}
		-|g_\beta(x)^{1/2}w|
		\right|=0
		\]
		for almost every $x\in B$.
		
		As $p_0$ ranges over $U_\beta$, the corresponding balls
		$B$ cover $\mathbb R^n$. Taking a countable subcover,
		we obtain the above identity for almost every
		$x\in\mathbb R^n$. Thus the local diffusion
		$g_\beta^{-1}$ satisfies condition~\textup{(iii)} of
		\cite[Theorem~1.3]{Radmacher}.
		By \cite[Corollary~4.12]{Radmacher}, $g_\beta^{-1}$
		satisfies the Rademacher property.
		Since $\beta\in\Lambda$ was arbitrary,
		\textup{(i)} follows from \cite[Lemma~6.6]{Radmacher}.
		
		It remains to prove the claim. Since $B\Subset E$, choose
		$\eta\in C_c^\infty(E)$ with $\eta=1$ on $B$ and define
		$u:M\to\mathbb R$ by
		\[
		u(p):=
		\begin{cases}
			\bigl((x_1\eta)\circ\phi_\beta\bigr)(p), & p\in V,\\
			0, & p\in M\setminus V.
		\end{cases}
		\]
		Then $\operatorname{supp}u\Subset V$ and, since
		$u_\beta(x)=x_1$ for every $x\in B$, we have
		\[
		Du_\beta(x)=e_1
		\qquad\text{for every }x\in B.
		\]
		Since $u_\beta=x_1\eta\in C_c^\infty(\mathbb R^n)$
		and the transition maps are locally bi-Lipschitz,
		$u_{\beta'}$ is locally Lipschitz on
		$\phi_{\beta'}(U_{\beta'}\cap U_\beta)$
		for every $\beta'\in\Lambda$.
		Since $\operatorname{supp}u\Subset V$, it follows that
		$u_{\beta'}\in W^{1,r}_{\mathrm{loc}}(\mathbb R^n)$.
		Moreover, by \eqref{ellip}, \eqref{riem-vol} and
		\eqref{eq:weak-differential-coordinate-norm}, we have
		\[
		\begin{aligned}
			\int_M\bigl(|u|^r+|\nabla_g u|_g^r\bigr)\,d\mu_g
			&=\int_E\bigl(|u_\beta|^r+
			|g_\beta^{-1/2}Du_\beta|^r\bigr)
			\sqrt{\det g_\beta}\,dx\\
			&\le C\int_E\bigl(|u_\beta|^r+|Du_\beta|^r\bigr)\,dx
			<\infty.
		\end{aligned}
		\]
		Hence $u\in W^{1,r}_{\mathrm{co}}(M,g,\mu_g)$.
		
		Since $\operatorname{supp}u\Subset V$, we have
		$|\nabla_g u|_g=0$ $\mu_g$-almost everywhere on $M\setminus V$.
		Thus \eqref{eq:bbm-manifold} and
		Lemma~\ref{lem:bbm-tail-estimate}\textup{(ii)} with $G=V$ give
		\[
		\lim_{\alpha\to1^-}(1-\alpha)
		\int_V\int_M
		\frac{|u(q)-u(p)|^r}{d_g(p,q)^{n+\alpha r}}
		\,d\mu_g(q)\,d\mu_g(p)
		=K_{n,r}\int_V|\nabla_g u|_g^r\,d\mu_g.
		\]
		Comparing this identity with
		\eqref{eq:manifold-bbm-local-identity} for $A=A_{\beta,m}$,
		we obtain
		\[
		\int_E\det(A_{\beta,m}(x)^{-1})
		\int_{S^{n-1}}|Du_\beta(x)\cdot w|^r H_{A_{\beta,m},r}(x,w)
		\,d\sigma(w)\,dx=0.
		\]
		Since $Du_\beta=e_1$ on $B$, the last assertion of
		Lemma~\ref{lem:manifold-bbm-local-identity} gives
		\eqref{eq:manifold-bbm-local-tangency} with $A=A_{\beta,m}$
		for almost every $x\in B$. Together with
		$A_{\beta,m}=g_\beta^{-1}$ on $B$ by
		\eqref{eq:manifold-bbm-truncated-diffusion}, this proves
		\eqref{eq:manifold-bbm-tangent-identity}.
	\end{proof}
	\section*{Declaration of AI use}
	
	This series of papers grew out of Xiangyu Tang's undergraduate
	thesis, completed in 2025. In that work, it was proved without AI
	assistance that the uniform tangent property of the intrinsic
	distance implies the intrinsic Bourgain--Brezis--Mironescu (BBM)
	formula. We later recognized that the uniform tangent property
	is equivalent to the Rademacher property. This observation led
	us to ask whether the two conditions in De Giorgi's definition
	of a quasi-Riemannian manifold are equivalent.
	This equivalence was established
	in~\cite[Theorem~1.1]{Radmacher}.
	For the extension to Lipschitz manifolds, we use the coordinate
	definition of Sobolev spaces given in~\cite[\S1]{Sobolev}.
	
	In the present paper, we used OpenAI's ChatGPT and Codex to help
	complete the proof that the intrinsic BBM formula implies the
	Rademacher property (Theorem~\ref{thm:1.1}). We also used these
	tools to help formulate the extension to compactly supported
	Sobolev functions on Lipschitz manifolds in
	Theorem~\ref{thm:manifold-bbm} and to develop the estimates in
	Lemma~\ref{lem:bbm-tail-estimate} for the contribution of pairs
	of points separated by a positive distance.
	In preparing the manuscript, we used these tools to organize
	the text, check cross-references, edit the English, and format
	the \LaTeX{} source.
	We take full responsibility for the content of this paper.

\end{document}